\documentclass[12pt,a4paper]{article}

\usepackage{graphicx} \usepackage{amsmath}
\usepackage{amssymb}
\usepackage{bm}
\usepackage{amsthm}
\usepackage{aliascnt}
\usepackage{mathrsfs}
\usepackage{mathtools}
\usepackage{needspace}
\usepackage[hidelinks]{hyperref}
\hypersetup{
  pdftitle={Lattice Analogues of Vertex Colouring: From Hypergraphs to Rank-Metric Codes},
  pdfauthor={Koji Imamura},
  pdfsubject={Matroidal presentations and colouring problems on finite lattices},
}
\usepackage{stmaryrd}
\usepackage{cleveref}
\usepackage{tikz}
\usepackage{tikz-cd}
\usepackage[final,markup=default,commentmarkup=footnote]{changes}
\usepackage{authblk}
\usepackage[inline]{enumitem}
\usepackage{xparse}
\usetikzlibrary{calc}

\providecommand{\PaperTheoremName}{Theorem}
\providecommand{\PaperLemmaName}{Lemma}
\providecommand{\PaperCorollaryName}{Corollary}
\providecommand{\PaperPropositionName}{Proposition}
\providecommand{\PaperConjectureName}{Conjecture}
\providecommand{\PaperQuestionName}{Question}
\providecommand{\PaperClaimName}{Claim}
\providecommand{\PaperDefinitionName}{Definition}
\providecommand{\PaperExampleName}{Example}
\providecommand{\PaperRemarkName}{Remark}

\newcommand{\DeclareSiblingTheorem}[5]{\newaliascnt{#1}{theorem}\newtheorem{#1}[#1]{#4}\aliascntresetthe{#1}\Crefname{#1}{#2}{#3}\Crefname{#1}{#4}{#5}}

\theoremstyle{plain}
\newtheorem{theorem}{\PaperTheoremName}[section]
\DeclareSiblingTheorem{lemma}{lemma}{lemmas}{\PaperLemmaName}{Lemmas}
\DeclareSiblingTheorem{corollary}{corollary}{corollaries}{\PaperCorollaryName}{Corollaries}
\DeclareSiblingTheorem{proposition}{proposition}{propositions}{\PaperPropositionName}{Propositions}
\DeclareSiblingTheorem{conjecture}{conjecture}{conjectures}{\PaperConjectureName}{Conjectures}
\DeclareSiblingTheorem{question}{question}{questions}{\PaperQuestionName}{Questions}
\DeclareSiblingTheorem{claim}{claim}{claims}{\PaperClaimName}{Claims}

\theoremstyle{definition}
\DeclareSiblingTheorem{definition}{definition}{definitions}{\PaperDefinitionName}{Definitions}
\DeclareSiblingTheorem{example}{example}{examples}{\PaperExampleName}{Examples}

\theoremstyle{remark}
\DeclareSiblingTheorem{remark}{remark}{remarks}{\PaperRemarkName}{Remarks}

\numberwithin{equation}{section}

\allowdisplaybreaks

\DeclareMathOperator{\At}{At}
\DeclareMathOperator{\cdim}{cdim}
\DeclareMathOperator{\cl}{cl}
\DeclareMathOperator{\Colourings}{Col}
\DeclareMathOperator{\colspan}{colspan}
\DeclareMathOperator{\covdim}{covdim}
\DeclareMathOperator{\Diff}{Diff}
\DeclareMathOperator{\ev}{ev}

\DeclareMathOperator{\Hom}{Hom}
\DeclareMathOperator{\id}{id}
\let\Im\relax
\DeclareMathOperator{\Im}{Im}

\DeclareMathOperator{\Mat}{Mat}
\DeclareMathOperator{\PG}{PG}
\DeclareMathOperator{\rank}{rank}

\DeclareMathOperator{\rowspan}{rowspan}
\DeclareMathOperator{\rsupp}{rsupp}
\DeclareMathOperator{\supp}{supp}

\DeclareMathOperator{\Tr}{Tr}
\DeclareMathOperator{\wt}{wt}

\newcommand{\ZeroSum}[2]{\Sigma_{#1}^{0}(#2)}

\newcommand{\bigmid}{\mathrel{}\middle\vert\mathrel{}}
\newcommand{\card}[1]{\left\lvert #1 \right\rvert}
\newcommand{\Flats}{\mathcal{F}}
\newcommand{\interval}[2]{\left\lbrack #1, #2 \right\rbrack}
\NewDocumentCommand{\len}{o g}{\ensuremath{\IfNoValueTF{#2}
      {\lVert \mathord{\cdot} \rVert}
      {\left\lVert #2 \right\rVert}\IfValueT{#1}{_{#1}}}}
\newcommand{\Parameters}{\mathsf{P}}
\newcommand*{\qbinom}[3]{\genfrac{[}{]}{0pt}{}{#1}{#2}_{#3}}
\newcommand{\res}[2]{\left. #1 \right\vert_{#2}}
\newcommand{\SP}{\widetilde{\Pi}}
\title{Lattice Analogues of Vertex Colouring:\\
From Hypergraphs to Rank-Metric Codes}

\author{Koji Imamura\thanks{Corresponding author:
\href{mailto:k-imamura@imi.kyushu-u.ac.jp}{k-imamura@imi.kyushu-u.ac.jp}.}}

\affil{Institute of Mathematics for Industry, Kyushu University,
744 Motooka, Nishi-ku, Fukuoka 819-0395, Japan}
\date{}
 
\begin{document}
  \maketitle
\begin{abstract}
  We formulate graph and weak hypergraph colouring on finite lattices.
  We characterise block codes compatible with the lattice, refine a
  critical-exponent bound, and classify join-preserving two-vertex constraints
  on subspace lattices.  We characterise realisation of incidence spaces
  by a single bilinear boundary map, a property not determined by the rank function.
  Each boundary representation identifies proper colourings modulo
  unconstrained directions with tuples of full joint rank support in its
  rank-metric code.
\end{abstract}
 
\section{Introduction}
\label{sec:introduction}

Birkhoff introduced the chromatic polynomial for maps, and Whitney extended
it to arbitrary graphs \cite{Birkhoff1913,Whitney1932}.  An edge set induces
a component partition and a colouring induces a colour-class partition; the
chosen edges are monochromatic precisely when the former refines the latter.
Rota used M\"obius inversion on the bond lattice---the flat lattice of the
graphic matroid---to relate the chromatic and matroid characteristic
polynomials \cite{Rota1964}.  Crapo and Rota recast this as the critical
problem for matroids represented over finite fields \cite{CrapoRota1970}.  The
critical exponent is the least number of linear functionals whose common
kernel avoids the represented points and, for graphic matroids, measures
colourability by a prime-power number of colours.

For hypergraphs, Helgason introduced hypermatroids, integer-valued submodular
generalisations of matroid rank, and a polynomial invariant including the
chromatic polynomial \cite{Helgason1974}.  Whittle's component-rank
polymatroid relates its characteristic polynomial and critical exponent to
weak proper colourings, those with no monochromatic hyperedge
\cite{Whittle1992}.  He extended these methods to integer-weighted finite
lattices and representable polymatroids \cite{Whittle1993,Whittle1994}.
Miller and Wakefield showed that the characteristic polynomial of the
subspace arrangement associated with an edge-coloured hypergraph counts its
proper vertex colourings \cite[Definition~3.3 and Theorem~3.8]{MillerWakefield2012}.
Alfarano constructs additive codes from hypergraphs, including non-uniform
ones, and relates weak vertex colourings to tuples of codewords whose
supports cover all coordinates
\cite[Section~4.2 and Proposition~4.15]{Alfarano2026Hypergraphic}.

Integer polymatroid ranks can also be realised by grouping elements of a
larger matroid, as shown by McDiarmid and Helgason
\cite{McDiarmid1973,Helgason1974}.  For finite lattices, the geometric-lattice
embedding theorem of Gr\"atzer and Kiss preserves a given strictly
increasing submodular rank \cite{GratzerKiss1986}.
These rank representations leave the choice of colouring constraints open.

Rank-metric codes, studied in matrix form by Delsarte and in extension-field
form by Gabidulin, measure distance by the rank of the difference
\cite{Delsarte1978,Gabidulin1985}.  Replacing subsets and cardinality by
subspaces and dimension over a field of order $q$ led to $q$-matroids, rank
structures on subspace lattices \cite{JurriusPellikaan2018}.  Rank-metric
codes in turn give rise to $q$-polymatroidal rank functions on these lattices
\cite{Shiromoto2019,GorlaJurriusLopezRavagnani2020}.  Their characteristic
polynomials satisfy Critical Theorems that count tuples of codewords whose
rank supports---the base-field subspaces detected by the codewords---span a
prescribed subspace
\cite{Jany2023,ImamuraShiromoto2024,AlfaranoByrne2026}.  Braun et al.\ studied
graphs with projective points as vertices and projective lines as edges
\cite{BraunEtAl2024}.  Building on their regular case, Ceria and Jurrius
required the edges through each non-isolated vertex to have a union that is
a subspace, whose dimension may vary with the vertex \cite{CeriaJurrius2026}.

We formulate vertex colouring on a general finite lattice through a
chromatic system.  Each colouring has a flat recording its unsatisfied
constraints.  A counting axiom relates the rank of each lattice element
to the number of colourings whose flat lies above it.  Maps into partition
and subspace lattices that preserve joins and the minimum give partition and linear
models, respectively.  Their counts follow from classical M\"obius inversion.
The concrete models retain more information: for linear constraints we
construct codes with vector-space coordinate blocks recovering each
colouring's entire flat, and characterise their compatibility with the
joins of the lattice.  Using the colouring problem restricted to a chosen
flat yields a refined upper bound for the critical exponent.

Assigning vertex sets to atoms gives lattice analogues of hypergraphs,
recovering the ordinary notions on Boolean lattices.  On subspace lattices,
edges are indexed by one-dimensional subspaces, whose linear dependencies
impose additional compatibility.  For join-preserving incidence with
exactly two vertices per atomic constraint, we prove that all pairs coincide,
with a triangle indexed by the three points of a binary projective line as
the sole alternative.  Linear constraints whose vertex coefficients sum to zero can have
arbitrarily large total rank even when every atomic incidence space is
one-dimensional.  For atomic incidence spaces of arbitrary dimension,
we determine when a single bilinear map realises all the prescribed spaces.
We call this a boundary representation and exhibit two incidence maps with
the same rank function for which only one admits such a representation.
The image of the dual boundary map is a rank-metric code, which we call the
coboundary code of the representation.  Duality identifies proper colourings
modulo unconstrained directions with tuples of full joint rank support in
this code.  Conversely, every linear rank-metric code admits a realisation
on labelled vertices.

The paper is organised as follows.  \Cref{sec:preliminaries} establishes the
lattice, rank and duality background used to describe colouring constraints.
\Cref{sec:chromatic-systems} compares partition and linear models,
characterises their compatible block codes, and derives the bound using
colourings on a restricted lattice.  \Cref{sec:partition-constraints} develops
lattice hypergraphs, establishes rank bounds and classifies two-vertex
incidence over subspace lattices, and explains
the obstruction to using partitions into subspaces instead.
\Cref{sec:q-hypergraphs} introduces linear incidence spaces, compares them
with partition constraints, and develops a partial-spread example, built
from subspaces with pairwise zero intersection.  Finally,
\Cref{sec:rank-metric-codes} characterises boundary representability,
relates vertex colourings to rank supports in coboundary codes, and gives
converse code realisations.
 
\section{Background} \label{sec:preliminaries}

Unless otherwise stated, all sets, lattices, and matroids are finite, and all
vector spaces are finite-dimensional.  We write $\mathbb{Z}_{\geq0}$ for the
nonnegative integers.

For a field $\mathbb{F}$ and an $\mathbb{F}$-space $W$, write
$\mathcal{L}_{\mathbb{F}}(W)$ for its lattice of subspaces.  For finite fields
$\mathbb{F}_{q}$ and $\mathbb{F}_{Q}$, we abbreviate this to $\mathcal{L}_{q}(W)$ and
$\mathcal{L}_{Q}(W)$, respectively.  If $E$ is an $\mathbb{F}_{q}$-space, let
$\mathbb{P}(E)$ be its set of one-dimensional subspaces.  Given a finite
extension $\mathbb{F}_{Q}/\mathbb{F}_{q}$, write
$U_{Q}\coloneqq U\otimes_{\mathbb{F}_{q}}\mathbb{F}_{Q}$ for $U\leq E$, including
$E_{Q}\coloneqq E\otimes_{\mathbb{F}_{q}}\mathbb{F}_{Q}$.

\subsection{Finite lattices and integral \texorpdfstring{$L$}{L}-polymatroids}
\label{subsec:lattices}

We use standard lattice terminology.  The minimum
and maximum of a lattice $L$ are $0_{L}$ and $1_{L}$, and
$\bigvee\emptyset=0_{L}$.  Its atoms form $\At(L)$; it is \emph{atomistic}
if every element is the join of the atoms below it.  The M\"obius function
$\mu_{L}\colon L\times L\to\mathbb{Z}$ is zero on pairs $X\nleq Y$ and satisfies
\begin{equation*}
  \mu_{L}(X,X)=1
  \quad\text{and}\quad
  \sum_{X\leq Z\leq Y}\mu_{L}(X,Z)=0 \quad (X<Y).
\end{equation*}
For functions $f,g\colon L\to A$ with $A$ an abelian group, we use upper-sum
M\"obius inversion in the form \cite[Section~3, Corollary~1]{Rota1964}
\begin{equation} \label{eq:mobius-inversion}
  f(X)=\sum_{Y\geq X}g(Y)
  \iff
  g(X)=\sum_{Y\geq X}\mu_{L}(X,Y)f(Y).
\end{equation}

A map $f\colon L\to L^{\prime}$ that preserves joins and the minimum has the right
adjoint \cite[pp.~35--36]{Derderian1967}
\begin{equation} \label{eq:right-adjoint}
  f^{\mathrm{R}} \colon L^{\prime} \to L, \;
  Y \mapsto \bigvee\left\{X\in L\bigmid f(X)\leq Y\right\}
  \quad\text{with}\quad
  f(X)\leq Y \iff X\leq f^{\mathrm{R}}(Y).
\end{equation}

\begin{definition}[{\cite[Definition~2.12]{AlfaranoByrne2026}}]
\label{def:integral-L-polymatroid}
An \emph{integral $L$-polymatroid} is a pair
$\mathcal{P}=(L,\rho)$ such that $\rho\colon L\to\mathbb{Z}$ is normalised,
increasing, and submodular: for all $X,Y\in L$,
\begin{equation*}
  \rho(0_{L})=0,
  \qquad X\leq Y\Longrightarrow\rho(X)\leq\rho(Y),
  \qquad
  \rho(X\vee Y)+\rho(X\wedge Y)\leq\rho(X)+\rho(Y).
\end{equation*}
\end{definition}

This language includes the familiar cases.  On a Boolean lattice $2^{E}$, an
integral polymatroid with $\rho(\{e\})\leq m$ is an $m$-polymatroid; for
$m=1$ it is a matroid.  If $E$ is an $\mathbb{F}_{q}$-space, then an integral
$\mathcal{L}_{q}(E)$-polymatroid satisfying $\rho(p)\leq m$ at every projective
point $p$ is a $(q,m)$-polymatroid, and the case $m=1$ is a $q$-matroid
\cite{JurriusPellikaan2018,Shiromoto2019}.

Latroids \cite{Vertigan2004} provide a related framework on modular lattices,
with rank increments bounded by those of a strictly increasing modular
length function \cite[Definition~2.1]{GorlaSalizzoni2025}.
Here the underlying finite lattice is arbitrary, and no length function is
specified.

For $\mathcal{P}=(L,\rho)$, define its \emph{closure operator}
and its set of \emph{flats} by
\begin{equation*}
  \cl_{\mathcal{P}} \colon L \to L, \,
  X \mapsto \bigvee\left\{Y\in L\bigmid \rho(X\vee Y)=\rho(X)\right\}
  \quad\text{and}\quad
  \Flats(\mathcal{P})
  \coloneqq\left\{F\in L\bigmid\cl_{\mathcal{P}}(F)=F\right\}.
\end{equation*}

\begin{lemma} \label{lem:polymatroid-closure}
The map $\cl_{\mathcal{P}}$ is a rank-preserving closure operator on $L$;
that is, it is extensive, increasing, and idempotent, and
$\rho \bigl( \cl_{\mathcal{P}}(X) \bigr) = \rho(X)$ for every $X\in L$.
\end{lemma}

\begin{proof}
For $X\in L$, put
$\mathcal{K}_{X}\coloneqq\left\{Y\in L\bigmid\rho(X\vee Y)=\rho(X)\right\}$.
If $Y,Z\in\mathcal{K}_{X}$, submodularity gives
\begin{equation*}
 \rho(X\vee Y\vee Z)
 +\rho\bigl((X\vee Y)\wedge(X\vee Z)\bigr)\leq2\rho(X).
\end{equation*}
Both terms are at least $\rho(X)$, so $\mathcal{K}_{X}$ is closed under joins.
Since $L$ is finite and $X\in\mathcal{K}_{X}$, its join
$\cl_{\mathcal{P}}(X)$ lies in $\mathcal{K}_{X}$ and above $X$.
This proves extensivity and rank preservation.

If $X\leq Z$ and $Y\in\mathcal{K}_{X}$, submodularity applied to
$X\vee Y$ and $Z$ gives
\begin{equation*}
 \rho(Z\vee Y)+\rho\bigl((X\vee Y)\wedge Z\bigr)
 \leq\rho(X)+\rho(Z).
\end{equation*}
The second term is at least $\rho(X)$, so $Y\in\mathcal{K}_{Z}$.
Thus $\mathcal{K}_{X}\subseteq\mathcal{K}_{Z}$ and closure is increasing.
Finally, if $\rho \bigl( \cl_{\mathcal{P}}(X) \vee Y \bigr) = \rho\bigl( \cl_{\mathcal{P}}(X) \bigr)$,
monotonicity and rank preservation imply $\rho(X\vee Y)=\rho(X)$.
Hence $Y\leq\cl_{\mathcal{P}}(X)$, which proves idempotence.
\end{proof}

Consequently, the flats form a lattice: their meet is inherited from $L$,
while $F\vee_{\Flats(\mathcal{P})}G=\cl_{\mathcal{P}}(F\vee_{L}G)$
and their minimum and maximum are $\cl_{\mathcal{P}}(0_{L})$ and $1_{L}$;
the former need not equal $0_{L}$ \cite{ByrneFulcher2023}.  Following the
weighted-lattice normalisation of \cite{Whittle1993}, we set
\begin{equation} \label{eq:L-polymatroid-characteristic-polynomial}
  P_{\mathcal{P}}(z)
  \coloneqq\sum_{X\in L}\mu_{L}(0_{L},X)
     z^{\rho(1_{L})-\rho(X)}.
\end{equation}
For an $\mathbb{F}_{q}$-space $E$ and $U\leq E$, the M\"obius function of
the subspace lattice is given by \cite[Section~5, Example~2]{Rota1964}
\begin{equation} \label{eq:subspace-mobius-function}
  \mu_{\mathcal{L}_{q}(E)}(0,U)
  =(-1)^{\dim_{\mathbb{F}_{q}}U}
    q^{\binom{\dim_{\mathbb{F}_{q}}U}{2}}.
\end{equation}

\subsection{Matroidal presentations}

For a matroid $M$ on a set $S$, write
$r_{M}\colon2^{S}\to\mathbb{Z}_{\geq0}$ for its rank function and
$\Flats(M)$ for its lattice of flats.
Classical embedding results realise polymatroid ranks in matroid flat
lattices.  The right adjoint sends matroid flats to polymatroid flats,
allowing colouring constraints to be expressed as inequalities in the
original lattice.

\begin{definition} \label{def:matroidal-presentation}
Let $\mathcal{P}=(L,\rho)$ be an integral $L$-polymatroid.  A
\emph{matroidal presentation} of $\mathcal{P}$ is a pair $(M,\xi)$, where
$M$ is a finite matroid and $\xi\colon L\to\Flats(M)$ preserves joins and the
minimum and satisfies $r_{M}\circ\xi=\rho$.
\end{definition}

\begin{lemma}
  \label{prop:presentation-flat-embedding}
  For a matroidal presentation $(M, \xi)$ of $\mathcal{P}$,
  with right adjoint $\xi^{\mathrm{R}} \colon \Flats(M) \to L$
  as in \eqref{eq:right-adjoint},
  \begin{equation} \label{eq:presentation-closure}
    \xi^{\mathrm{R}}\xi(X) = \cl_{\mathcal{P}}(X)
    \quad \text{for every } X \in L.
  \end{equation}
  Moreover, $\xi^{\mathrm{R}}(F)$ is a flat of $\mathcal{P}$
  for every $F \in \Flats(M)$, and the restriction
  $\xi \colon \Flats(\mathcal{P}) \to \Flats(M)$ is
  a rank-preserving join-embedding.
\end{lemma}

\begin{proof}
  Join preservation and strict increase of matroid rank
  on flats give
  \begin{equation*}
    \xi(Y) \leq \xi(X)
    \iff \xi(X \vee Y) = \xi(X)
    \iff \rho(X \vee Y) = \rho(X).
  \end{equation*}
  Taking joins over $Y$ proves \eqref{eq:presentation-closure}.
  For $\widetilde{F} \coloneqq \xi^{\mathrm{R}}(F)$,
  adjunction gives $\xi(\widetilde{F}) \leq F$,
  and hence $\cl_{\mathcal{P}}(\widetilde{F}) = \xi^{\mathrm{R}}\xi(\widetilde{F}) \leq \xi^{\mathrm{R}}(F) = \widetilde{F}$;
  extensivity makes $\widetilde{F}$ a flat.
  On flats, \eqref{eq:presentation-closure}
  makes $\xi$ injective and order-reflecting.
  Finally, $\xi\bigl( \cl_{\mathcal{P}}(X) \bigr) = \xi(X)$
  because these nested matroid flats have the same rank,
  so $\xi$ also preserves joins in $\Flats(\mathcal{P})$.
\end{proof}

The following is a consequence of the classical isometric embedding theorem
of Gr\"atzer and Kiss \cite[Theorem~3]{GratzerKiss1986}.

\begin{corollary}
  \label{prop:matroidal-presentation}
  Every integral $L$-polymatroid $\mathcal{P}$
  admits a matroidal presentation $(M, \xi)$
  for which the restriction of $\xi$ to $\Flats(\mathcal{P})$
  preserves meets as well as joins.
\end{corollary}

\begin{proof}
  The restriction $\rho \colon \Flats(\mathcal{P}) \to \mathbb{Z}$
  is normalised and strictly increasing:
  if flats $F^{\prime} < F$ had equal rank,
  then $F \leq \cl_{\mathcal{P}}(F^{\prime}) = F^{\prime}$.
  It is submodular because closure preserves rank
  and the meet of flats is their meet in $L$.
  Thus, \cite[Theorem~3]{GratzerKiss1986} gives
  a rank-preserving lattice embedding
  $\iota \colon \Flats(\mathcal{P}) \hookrightarrow \Flats(M)$
  for a finite matroid $M$.
  Since $\rho\bigl( \cl_{\mathcal{P}}(0_{L}) \bigr) = 0$,
  the embedding sends the minimum to the minimum.
  The corestriction
  $\cl_{\mathcal{P}} \colon L \to \Flats(\mathcal{P})$
  preserves joins and the minimum.
  Hence $\xi \coloneqq \iota \circ \cl_{\mathcal{P}} \colon L \to \Flats(M)$
  is a matroidal presentation,
  and its restriction to the flats is $\iota$.
\end{proof}

Meet preservation is not required of every presentation.
The difference-space map below gives
a counterexample over a finite field.

\subsection{Partition lattices and difference spaces}

Let $V$ be a nonempty finite set.
Its partition lattice $\Pi(V)$ is ordered by refinement.
The minimum is the discrete partition
$\widehat{0}=\left\{\{v\}\bigmid v\in V\right\}$, and the maximum is
the one-block partition $\widehat{1}=\{V\}$.
The rank function $r_{\Pi(V)} \colon \Pi(V) \to \mathbb{Z}_{\geq 0}$
is given by
$r_{\Pi(V)}(\sigma) \coloneqq \card{V} - \card{\sigma}$,
and there is a rank-preserving isomorphism
\begin{equation} \label{eq:partition-flat-isomorphism}
  \Pi(V) \cong \Flats \bigl( M(K_{V}) \bigr),
\end{equation}
where $K_{V}$ is the complete graph on $V$
and $M(K_{V})$ is its cycle matroid.
This isomorphism sends $\sigma$ to the edges
whose endpoints belong to the same block \cite[p.~54]{Oxley2011}.

Let $\mathbb{F}$ be a field and let $(\mathbf{e}_{v})_{v\in V}$
be the standard basis of $\mathbb{F}^{V}$.
Define the \emph{zero-sum space on $V$} by
\begin{equation*}
  \ZeroSum{\mathbb{F}}{V} \coloneqq
  \left\{
    z \in \mathbb{F}^{V} \bigmid \sum_{v \in V} z_{v} = 0
  \right\}.
\end{equation*}
The \emph{difference-space map}
$\Diff_{\mathbb{F}, V} \colon \Pi(V) \to \mathcal{L}_{\mathbb{F}}\bigl( \ZeroSum{\mathbb{F}}{V} \bigr)$
assigns to $\sigma \in \Pi(V)$ the subspace
\begin{equation} \label{eq:difference-space}
  \Diff_{\mathbb{F},V}(\sigma)
  \coloneqq
  \left\langle
    \mathbf{e}_{u}-\mathbf{e}_{v}
    \bigmid u \sim_{\sigma} v
  \right\rangle_{\mathbb{F}}.
\end{equation}
Here $u \sim_{\sigma} v$ means that $u$ and $v$
lie in the same block of $\sigma$.
Equivalently, its elements are the vectors
whose coordinates sum to zero on each block of $\sigma$.
In particular,
$\Diff_{\mathbb{F}, V}(\widehat{1}) = \ZeroSum{\mathbb{F}}{V}$.
For distinct $u, v \in V$, the one-dimensional subspace
$\mathbb{F}(\mathbf{e}_{u} - \mathbf{e}_{v}) \leq \ZeroSum{\mathbb{F}}{V}$
is a \emph{root line}.

\begin{lemma} \label{lem:difference-spaces}
  The difference-space map
  $\Diff_{\mathbb{F}, V} \colon \Pi(V) \to \mathcal{L}_{\mathbb{F}}(\ZeroSum{\mathbb{F}}{V})$
  is injective, preserves joins and the minimum, and satisfies
  \begin{equation} \label{eq:difference-space-properties}
    \dim_{\mathbb{F}}\Diff_{\mathbb{F},V}(\sigma)=r_{\Pi(V)}(\sigma)
    \quad\text{and}\quad
    \Diff_{\mathbb{F},V}(\sigma \vee \tau)
      =\Diff_{\mathbb{F}, V}(\sigma) + \Diff_{\mathbb{F}, V}(\tau).
  \end{equation}
  It need not preserve meets.
\end{lemma}

\begin{proof}
  Under \eqref{eq:partition-flat-isomorphism},
  the root vectors $\mathbf{e}_{u} - \mathbf{e}_{v}$
  represent the complete graphic matroid \cite[Lemma~5.1.3]{Oxley2011}.
  Matroid closure leaves their span unchanged,
  which gives both identities and join preservation.
  Moreover, $u$ and $v$ are in the same block of $\sigma$
  exactly when $\mathbf{e}_{u} - \mathbf{e}_{v} \in \Diff_{\mathbb{F}, V}(\sigma)$,
  proving injectivity.
  In general only
  $\Diff_{\mathbb{F}, V}(\sigma \wedge \tau) \leq \Diff_{\mathbb{F}, V}(\sigma) \cap \Diff_{\mathbb{F}, V}(\tau)$
  holds.
  For example, take $V \coloneqq \{ 1, 2, 3, 4 \}$,
  $\sigma \coloneqq \{ \{ 1, 2 \}, \{ 3, 4 \} \}$,
  and $\tau \coloneqq \{ \{ 1, 3 \}, \{ 2, 4 \}\}$.
  Then $\sigma \wedge \tau = \widehat{0}$,
  whereas $\mathbf{e}_{1} - \mathbf{e}_{2} - \mathbf{e}_{3} + \mathbf{e}_{4}$
  is a nonzero vector in
  $\Diff_{\mathbb{F}, V}(\sigma) \cap \Diff_{\mathbb{F}, V}(\tau)$.
\end{proof}

\subsection{Rank-metric codes and rank support}
\label{subsec:operator-code-background}

We describe rank-metric codes by linear maps
so that duality can be used without choosing bases.
Let $Q \coloneqq q^{s}$ with $s \geq 1$,
let $E$ be an $\mathbb{F}_{q}$-space,
and let $R$ be an $\mathbb{F}_{Q}$-space.
The space $E$ is the ground space for the associated $q$-polymatroids
and will also serve as an edge space:
its one-dimensional subspaces will index
the edges of our incidence-space $q$-hypergraphs in \Cref{sec:q-hypergraphs}.
The space $R$ will appear as the right factor
of $E_{Q}\otimes_{\mathbb{F}_{Q}}R$
in our generalisation of graph boundary maps
from edge spaces to zero-sum spaces on vertices in \Cref{sec:rank-metric-codes}.

Write
$(-)^{\ast}$ for the $\mathbb{F}_{Q}$-dual and $(-)^{\vee}$ for the
$\mathbb{F}_{q}$-dual, and set
$\mathcal{V}\coloneqq\Hom_{\mathbb{F}_{Q}}(E_{Q},R^{\ast})$.
Identify $E$ with the $\mathbb{F}_{q}$-subspace $E\otimes 1$ of $E_{Q}$
and restrict scalars on $R^{\ast}$ to $\mathbb{F}_{q}$.
For $\mathbb{F}_{Q}$-linear maps $c,c^{\prime}\colon E_{Q}\to R^{\ast}$,
their restrictions $\res{c}{E},\res{c^{\prime}}{E}\colon E\to R^{\ast}$
are $\mathbb{F}_{q}$-linear.  The rank weight
$\wt_{q}\colon\mathcal{V}\to\mathbb{Z}_{\geq0}$
and distance
$d_{q}\colon\mathcal{V}\times\mathcal{V}\to\mathbb{Z}_{\geq0}$
are defined by
\begin{equation}
 \wt_{q}(c)\coloneqq\rank_{\mathbb{F}_{q}}(\res{c}{E}),
 \qquad d_{q}(c,c^{\prime})\coloneqq\wt_{q}(c-c^{\prime}).
 \label{eq:restricted-q-rank-metric}
\end{equation}
The restriction map
$\mathcal{V}\to\Hom_{\mathbb{F}_{q}}(E,R^{\ast})$,
$c\mapsto\res{c}{E}$, is an $\mathbb{F}_{q}$-linear isomorphism by the
universal property of the tensor product.
Put $n\coloneqq\dim_{\mathbb{F}_{q}}E$ and
$r\coloneqq\dim_{\mathbb{F}_{Q}}R$.  Relative to an $\mathbb{F}_{q}$-basis
of $E$ and the dual of an $\mathbb{F}_{Q}$-basis of $R$, the matrix of $c$
has $n$ columns and $r$ rows over $\mathbb{F}_{Q}$.
Expanding its entries in an $\mathbb{F}_{q}$-basis of $\mathbb{F}_{Q}$ gives
a matrix $M_{c}\in\Mat_{sr\times n}(\mathbb{F}_{q})$
representing $\res{c}{E}$, and
$d_{q}(c,c^{\prime})=\rank_{\mathbb{F}_{q}}(M_{c}-M_{c^{\prime}})$.
An $\mathbb{F}_{Q}$-linear subspace $\mathcal{C}\leq\mathcal{V}$, equipped with the
restriction of $d_{q}$, is therefore a rank-metric code in the classical
matrix sense \cite{Delsarte1978,BNRS2019}, with an additional
$\mathbb{F}_{Q}$-linear structure.  Its elements are called \emph{codewords}.
When $Q=q$, every linear matrix code is obtained in this way.
When $R=\mathbb{F}_{Q}$, evaluation on a basis of $E$ identifies
$\mathcal{C}$ with an $\mathbb{F}_{Q}$-linear vector rank-metric code.

Rank support describes matrix row spaces without choosing bases.
For $U\leq E$, define its \emph{annihilator} $U^{\circ}\leq E^{\vee}$
to be the space of $\mathbb{F}_{q}$-linear forms
$\lambda\colon E\to\mathbb{F}_{q}$ vanishing on $U$.

We use the following basis-free extension of rank support for vector
rank-metric codes.

\begin{definition}[{cf.\ \cite[Definition~2.1]{JurriusPellikaan2017}}]
\label{def:q-rank-support}
Let $c\colon E_{Q}\to R^{\ast}$ be $\mathbb{F}_{Q}$-linear.
Denote the $\mathbb{F}_{q}$-dual of its restriction by
$(\res{c}{E})^{\vee}\colon(R^{\ast})^{\vee}\to E^{\vee}$.
The \emph{$q$-rank support} of $c$ is
\begin{equation}
 \rsupp_{q}(c)
 \coloneqq\bigl(\ker(\res{c}{E})\bigr)^{\circ}
 =\Im \bigl( (\res{c}{E})^{\vee} \bigr) \leq E^{\vee}.
 \label{eq:q-rank-support}
\end{equation}
For a code subspace $\mathcal{A}\leq\mathcal{C}$, set
$\rsupp_{q}(\mathcal{A})
\coloneqq\sum_{c\in\mathcal{A}}\rsupp_{q}(c)$.
\end{definition}

For $S\leq E^{\vee}$, define the \emph{subcode supported in $S$} by
\begin{equation*}
 \mathcal{C}(S)\coloneqq
 \left\{c\in\mathcal{C}\bigmid\rsupp_{q}(c)\leq S\right\}.
\end{equation*}
Under the dual-basis identification $E^{\vee}\cong\mathbb{F}_{q}^{n}$,
$\rsupp_{q}(c)$ is the row space of $M_{c}$.
Rank--nullity gives
$\dim_{\mathbb{F}_{q}}\rsupp_{q}(c)=\wt_{q}(c)$.
Linear combinations of maps vanish on their common kernel, so each
$\mathcal{C}(S)$ is $\mathbb{F}_{Q}$-linear.
For $S,T\leq E^{\vee}$, we have
$\mathcal{C}(S\cap T)=\mathcal{C}(S)\cap\mathcal{C}(T)$ and
$\mathcal{C}(S)+\mathcal{C}(T)\leq\mathcal{C}(S+T)$.

For $U\leq E$, restricting codewords $c\colon E_{Q}\to R^{\ast}$ gives
$\res{c}{U_{Q}}\colon U_{Q}\to R^{\ast}$.
The associated restriction-rank function
$\rho_{\mathcal{C}}\colon\mathcal{L}_{q}(E)\to\mathbb{Z}_{\geq0}$ uses
the extension field:
\begin{equation}
 \rho_{\mathcal{C}}(U)\coloneqq\dim_{\mathbb{F}_{Q}}\Im\left(
 \mathcal{C}\to\Hom_{\mathbb{F}_{Q}}(U_{Q},R^{\ast}),\;
 c\mapsto\res{c}{U_{Q}}\right).
 \label{eq:code-restriction-rank}
\end{equation}
The kernel of restriction is
$\mathcal{C}(U^{\circ})=\left\{c\in\mathcal{C}\bigmid\res{c}{U_{Q}}=0\right\}$,
so $\rho_{\mathcal{C}}(U)=\dim_{\mathbb{F}_{Q}}\mathcal{C}
-\dim_{\mathbb{F}_{Q}}\mathcal{C}(U^{\circ})$.
The subcode identities above, together with the interchange of sums and
intersections under annihilators, show that
$\mathcal{P}_{\mathcal{C}}\coloneqq(\mathcal{L}_{q}(E),\rho_{\mathcal{C}})$ is an
integral $\mathcal{L}_{q}(E)$-polymatroid; if $r\geq1$,
it is a $(q,r)$-polymatroid.  After restriction of scalars, the corresponding
matrix-code rank function is $s\rho_{\mathcal{C}}$
\cite[Definition~2.37]{AlfaranoByrne2026}.
Write $P_{\mathcal{C}}$ for the characteristic polynomial of
$\mathcal{P}_{\mathcal{C}}$, with the normalisation
\eqref{eq:L-polymatroid-characteristic-polynomial}.

For codewords $c_{1},\ldots,c_{t}\in\mathcal{C}$, taking annihilators of
common kernels gives the standard identity
(cf.\ \cite[Proposition~2.3(4)]{JurriusPellikaan2017})
\begin{equation}
  \rsupp_{q}
  \bigl( \langle c_{1}, \dots, c_{t} \rangle_{\mathbb{F}_{Q}} \bigr)
  =\sum_{i=1}^{t}\rsupp_{q}(c_{i}).
  \label{eq:span-joint-rank-support}
\end{equation}
The \emph{rank-support covering dimension}
(cf.\ \cite[Definition~4.6]{AlfaranoByrne2026}) is
\begin{equation*}
 \covdim_{q}(\mathcal{C})
 \coloneqq\min\left\{\dim_{\mathbb{F}_{Q}}\mathcal{A}\bigmid
 \mathcal{A}\leq\mathcal{C},\,
 \rsupp_{q}(\mathcal{A})=E^{\vee}\right\},
\end{equation*}
with value $\infty$ if the set is empty; compare the Hamming-support
invariant of \cite{BritzShiromoto2016}.
A vector code has full rank support exactly when the columns of a generator
matrix are
$\mathbb{F}_{q}$-linearly independent, as in the code--$q$-system correspondence
\cite[Theorem~2]{Randrianarisoa2020}.
 
\section{Chromatic systems}
\label{sec:chromatic-systems}

A lattice formulation of colouring must specify
both the colouring objects and the constraints
they leave unsatisfied.
A matroidal presentation realises rank
but does not provide these data.
We therefore define chromatic systems on general finite lattices,
then construct partition and linear models
and show how they agree on vertex colourings.

\subsection{Colouring data and models}

\begin{definition} \label{def:chromatic-system}
  \label{def:rank-compatible-system}
  A \emph{chromatic system} $\Gamma$ on $\mathcal{P} = (L, \rho)$
  consists of an infinite parameter set $\Parameters_{\Gamma} \subseteq \mathbb{Z}_{\geq 1}$,
  an integer $d \geq \rho(1_{L})$, and,
  for each $k \in \Parameters_{\Gamma}$,
  a finite set $\Colourings_{\Gamma}(k)$ and an associated-flat map
  $F_{\Gamma, k} \colon \Colourings_{\Gamma}(k) \to \Flats(\mathcal{P})$
  satisfying
  \begin{equation} \label{eq:rank-compatible-count}
    \card{\left\{\gamma\in\Colourings_{\Gamma}(k)
          \bigmid X\leq F_{\Gamma,k}(\gamma)\right\}}
    =k^{d-\rho(X)}
    \quad\text{for every } X \in L.
  \end{equation}
  We call $d$ the \emph{degree} of $\Gamma$
  and write $\deg\Gamma \coloneqq d$.
  A colouring $\gamma \in \Colourings_{\Gamma}(k)$
  is \emph{proper} if $F_{\Gamma, k}(\gamma) = 0_{L}$.
\end{definition}

The degree is unique: choosing an admissible $k > 1$
and setting $X=0_{L}$ in \eqref{eq:rank-compatible-count}
gives $\card{\Colourings_{\Gamma}(k)} = k^{\deg\Gamma}$.
If $0_{L}$ is not a flat, no colouring is proper.
Otherwise, properness is equivalent to $a \nleq F_{\Gamma,k}(\gamma)$
for every $a \in \At(L)$.
For a matroidal presentation $(M, \xi)$ of $\mathcal{P}$,
\Cref{prop:presentation-flat-embedding} allows us
to regard the right adjoint as a map $\xi^{\mathrm{R}} \colon \Flats(M) \to \Flats(\mathcal{P})$.
Given a finite set $\Omega$ of colouring objects
and a map $\widetilde{F} \colon \Omega \to \Flats(M)$,
define $F \colon \Omega \to \Flats(\mathcal{P})$ by composition:
\begin{equation} \label{eq:presented-associated-flat}
  F \coloneqq \xi^{\mathrm{R}} \circ \widetilde{F},
  \qquad
  X \leq F(\gamma)
  \iff \xi(X) \leq \widetilde{F}(\gamma).
\end{equation}
If, for each $k$ in an infinite set of positive integers,
we choose these data so that, for every $X \in L$,
exactly $k^{d-\rho(X)}$ elements $\gamma \in \Omega$
satisfy $\xi(X) \leq \widetilde{F}(\gamma)$,
with a common integer $d \geq \rho(1_{L})$,
the choices define a chromatic system $\Gamma$ of degree $d$
with that parameter set.
At parameter $k$, set $\Colourings_{\Gamma}(k) \coloneqq \Omega$
and $F_{\Gamma, k} \coloneqq F$ using the data chosen for that parameter.

We first apply this construction to partition constraints.
Let $V$ be nonempty,
let $\pi \colon L \to \Pi(V)$ preserve joins and the minimum,
and define $\rho \colon L \to \mathbb{Z}_{\geq 0}$
by $\rho \coloneqq r_{\Pi(V)} \circ \pi$.
This is an integral $L$-polymatroid rank:
$\pi(X \wedge Y) \leq \pi(X) \wedge \pi(Y)$,
so submodularity follows from that of $r_{\Pi(V)}$.
Write $\mathcal{P}_{\pi} \coloneqq (L, \rho)$.
We call $\pi$ a \emph{partition model} of $\mathcal{P}_{\pi}$.
Let $C$ be a nonempty finite colour set
and put $k \coloneqq \card{C}$.
A colouring with colours in $C$ is a map $\gamma \colon V \to C$;
write $V/{\sim_{\gamma}}$ for the partition into
the nonempty fibres $\gamma^{-1}(\{ c \})$ as $c$ ranges over $C$.
Let $\pi^{\mathrm{R}} \colon \Pi(V) \to L$ be the right adjoint.
Define
\begin{equation} \label{eq:partition-associated-flat}
  F_{\pi, C} \colon C^{V} \to \Flats(\mathcal{P}_{\pi}),
  \qquad
  \gamma \mapsto \pi^{\mathrm{R}}(V/{\sim_{\gamma}}).
\end{equation}
This is the construction \eqref{eq:presented-associated-flat}
for the presentation through \eqref{eq:partition-flat-isomorphism}.
Since $\pi(X) \leq V/{\sim_{\gamma}}$ exactly when
$\gamma$ is constant on every block of $\pi(X)$,
there are $k^{\card{\pi(X)}} = k^{\card{V} - \rho(X)}$
such colourings.
Choosing one colour set $C$ of each positive cardinality
gives a \emph{partition chromatic system} $\Gamma_{\pi}$
on $\mathcal{P}_{\pi}$ with parameter set $\mathbb{Z}_{\geq 1}$
and degree $\card{V}$.
At parameter $k$, its colouring set is
$\Colourings_{\Gamma_{\pi}}(k) \coloneqq \left\{ \gamma \colon V \to C \right\} = C^{V}$
for the chosen colour set $C$, and its associated-flat map is
$F_{\Gamma_{\pi}, k} \coloneqq F_{\pi, C} \colon C^{V} \to \Flats(\mathcal{P}_{\pi})$.
The chosen colour sets form part of $\Gamma_{\pi}$.
A colouring is proper precisely when,
for each atom $a \in \At(L)$,
it is nonconstant on at least one block of $\pi(a)$.

For the linear version, let $\mathbb{F}_{Q}$ be finite,
let $W \leq \widetilde{W}$ be $\mathbb{F}_{Q}$-spaces,
let $\Delta \colon L \to \mathcal{L}_{Q}(W)$
preserve joins and the minimum, and define
$\rho \colon L \to \mathbb{Z}_{\geq 0}$,
$X \mapsto \dim_{\mathbb{F}_{Q}} \Delta(X)$.
This again defines an integral $L$-polymatroid,
since $\Delta(X \wedge Y) \leq \Delta(X) \cap \Delta(Y)$
and dimension is submodular.
Write $\mathcal{P}_{\Delta} \coloneqq (L, \rho)$.
We call $\Delta$ a \emph{linear model} of
$\mathcal{P}_{\Delta}$ over $\mathbb{F}_{Q}$.
Identifying $\mathcal{L}_{Q}(W)$ with the flat lattice
of the projective-geometry matroid associated with $W$
makes $\Delta$ a matroidal presentation.
Let $\Delta^{\mathrm{R}} \colon \mathcal{L}_{Q}(W) \to L$
be its right adjoint.
The \emph{linear chromatic system} $\Gamma_{\widetilde{W}}^{\mathrm{lin}}$
has parameter and colouring sets
\begin{equation} \label{eq:linear-chromatic-system}
  \Parameters_{\Gamma_{\widetilde W}^{\mathrm{lin}}}
    \coloneqq \left\{ Q^{t} \bigmid t \geq 0 \right\}
  \quad\text{and}\quad
  \Colourings_{\Gamma_{\widetilde W}^{\mathrm{lin}}}(Q^{t})
    \coloneqq \Hom_{\mathbb{F}_{Q}}(\widetilde{W}, \mathbb{F}_{Q}^{t}).
\end{equation}
Thus a colouring at parameter $Q^{t}$ is
an $\mathbb{F}_{Q}$-linear map $T \colon \widetilde{W} \to \mathbb{F}_{Q}^{t}$.
The associated-flat map is
\begin{equation} \label{eq:linear-associated-flat}
  F_{\Gamma_{\widetilde{W}}^{\mathrm{lin}}, Q^{t}} \colon
  \Hom_{\mathbb{F}_{Q}}(\widetilde W,\mathbb{F}_{Q}^{t})
  \to \Flats(\mathcal{P}_{\Delta}),
  \qquad
  T \mapsto \Delta^{\mathrm{R}}(\ker T \cap W).
\end{equation}
The restriction map
$\Hom_{\mathbb{F}_{Q}}(\widetilde{W}, \mathbb{F}_{Q}^{t})
\to \Hom_{\mathbb{F}_{Q}}(W, \mathbb{F}_{Q}^{t})$
preserves the associated flat
and has fibres of size $(Q^{t})^{\dim \widetilde{W} - \dim W}$.
By adjunction, the condition
$X \leq F_{\Gamma_{\widetilde{W}}^{\mathrm{lin}}, Q^{t}}(T)$
is $\Delta(X) \leq \ker T$,
and there are $(Q^{t})^{\dim \widetilde{W} - \rho(X)}$ such maps.
Hence these data form a chromatic system of degree $\dim \widetilde{W}$,
and $T$ is proper exactly when
$\Delta(a) \nleq \ker T$ for every atom $a$.

The partition-difference map identifies the two constructions
at finite-field parameters.
Take $W \coloneqq \ZeroSum{\mathbb{F}_{Q}}{V}$,
$\widetilde{W} \coloneqq \mathbb{F}_{Q}^{V}$ and
$\Delta \coloneqq \Diff_{\mathbb{F}_{Q}, V} \circ \pi \colon L \to \mathcal{L}_{Q}(W)$.
By \Cref{lem:difference-spaces},
the two rank functions agree;
write $\mathcal{P} \coloneqq \mathcal{P}_{\pi} = \mathcal{P}_{\Delta}$
for their common polymatroid.
For each $t \geq 0$, choose $C \coloneqq \mathbb{F}_{Q}^{t}$
as the colour set at parameter $Q^{t}$ in the partition system.
A vertex colouring $\gamma \colon V \to \mathbb{F}_{Q}^{t}$
extends uniquely to an $\mathbb{F}_{Q}$-linear map
$\widetilde{\gamma} \colon \mathbb{F}_{Q}^{V} \to \mathbb{F}_{Q}^{t}$
satisfying $\widetilde{\gamma}(\mathbf{e}_{v}) = \gamma(v)$
for every $v \in V$, and
\begin{equation} \label{eq:vertex-linear-compatibility}
  \gamma(u) = \gamma(v)
  \iff \widetilde{\gamma}(\mathbf{e}_{u} - \mathbf{e}_{v}) = 0.
\end{equation}
By \eqref{eq:vertex-linear-compatibility},
$\pi(X) \leq V/{\sim_{\gamma}}$
if and only if $\Delta(X) \leq \ker \widetilde{\gamma}$,
for every $X \in L$.
Consequently, the bijection $\gamma \mapsto \widetilde{\gamma}$
preserves associated flats,
as expressed by the commutative diagram
\begin{equation*}
  \begin{tikzcd}[column sep=large, row sep=large]
    (\mathbb{F}_{Q}^{t})^{V}
    \arrow[r, "\gamma \mapsto \widetilde{\gamma}", "\sim"']
    \arrow[dr, "F_{\Gamma_{\pi}, Q^{t}}"']
    & \Hom_{\mathbb{F}_{Q}}(\mathbb{F}_{Q}^{V},\mathbb{F}_{Q}^{t})
    \arrow[d, "F_{\Gamma_{\widetilde W}^{\mathrm{lin}}, Q^{t}}"] \\
    & \Flats(\mathcal{P}).
  \end{tikzcd}
\end{equation*}
Restricting these linear colourings to $W$
factors out common translations:
the restriction map
$\Hom_{\mathbb{F}_{Q}}(\widetilde{W}, \mathbb{F}_{Q}^{t})
\to \Hom_{\mathbb{F}_{Q}}(W, \mathbb{F}_{Q}^{t})$
is surjective with fibres of cardinality $Q^{t}$,
and two vertex colourings lie in the same fibre
exactly when they differ by a common translation.

A single partition constraint may involve several non-singleton blocks.
For example, a \emph{star colouring} is a proper vertex colouring in which
every four-vertex path uses at least three colours
\cite[Section~1]{AlbertsonEtAl2004}.

\begin{example} \label{ex:star-colouring}
Let $G=(V,E)$ be a simple graph with $V$ nonempty.  Let $\mathscr{P}$
be the set of ordered paths $p=(v_{1},v_{2},v_{3},v_{4})$ on four distinct
vertices; the paths need not be induced.  For $uv\in E$, let
$\sigma_{uv}\in\Pi(V)$ have $\{u,v\}$ as its only non-singleton block.
For $p\in\mathscr{P}$, let $\tau_{p}\in\Pi(V)$ have non-singleton blocks
$\{v_{1},v_{3}\}$ and $\{v_{2},v_{4}\}$.

On the product Boolean lattice $L\coloneqq2^{E}\times2^{\mathscr{P}}$,
define
\begin{equation*}
  \pi \colon L \to \Pi(V),
  \qquad
  (A, B) \mapsto \left( \bigvee_{uv \in A} \sigma_{uv} \right) \vee \left( \bigvee_{p \in B} \tau_{p} \right).
\end{equation*}
This map preserves joins and the minimum,
so it defines a partition model with rank $\rho \colon L \to \mathbb{Z}_{\geq 0}$ given by
$\rho(A, B) \coloneqq \card{V} - \card{\pi(A,B)}$.
For a nonempty finite colour set $C$, a colouring $\gamma \colon V \to C$ is proper
in this model exactly when adjacent vertices have different colours and,
on every $p\in\mathscr{P}$, the equalities
$\gamma(v_{1})=\gamma(v_{3})$ and $\gamma(v_{2})=\gamma(v_{4})$
do not both hold.  These are precisely the star colourings of $G$.
In the linear model over $\mathbb{F}_{Q}$, the path atom has constraint space
\begin{equation*}
 \left\langle\mathbf{e}_{v_{1}}-\mathbf{e}_{v_{3}},
               \mathbf{e}_{v_{2}}-\mathbf{e}_{v_{4}}\right\rangle
 \leq\ZeroSum{\mathbb{F}_{Q}}{V}.
\end{equation*}
Thus a single atom records two simultaneous equalities, as in the
edge-coloured hypergraphic arrangements of
\cite[Definitions~2.2--2.3]{MillerWakefield2012}.
\end{example}

\subsection{Block codes and lattice compatibility}

For an ordinary uniform hypergraph,
vertex labellings give tuples of codewords
whose joint support detects properness \cite[Proposition~4.15]{Alfarano2026Hypergraphic}.
The linear model above admits a corresponding construction
on any finite lattice, preserving the entire associated flat.
We also characterise the codes
that arise for a given lattice.

Choose $J \subseteq L \setminus \{ 0_{L} \}$
that generates $L$ under joins, and write
$J_{X} \coloneqq \left\{ j \in J \bigmid j \leq X \right\}$,
so $X = \bigvee J_{X}$.
One may take the nonzero join-irreducible elements,
namely those that are not joins of two strictly smaller elements;
when $L$ is atomistic, its atoms suffice.
A \emph{block code} is an $\mathbb{F}_{Q}$-linear subspace
$\mathcal{C} \leq \bigoplus_{j \in J} B_{j}$
of a direct sum of vector spaces;
its elements are called \emph{codewords}.
For $A \subseteq J$, let
$\pi_{A} \colon \bigoplus_{j \in J} B_{j} \to \bigoplus_{j \in A} B_{j}$
be coordinate projection, and define
$r_{\mathcal{C}} \colon 2^{J} \to \mathbb{Z}_{\geq 0}$,
$A \mapsto \dim_{\mathbb{F}_{Q}} \pi_{A}(\mathcal{C})$.
The joint block support of a tuple consists of
the coordinates at which at least one member is nonzero.

For the linear model above,
$\Delta(1_{L})$ is the sum of all constraint spaces.
Here and below the duals are over $\mathbb{F}_{Q}$;
thus $\Delta(1_{L})^{\ast}$ consists of linear forms
$h \colon \Delta(1_{L}) \to \mathbb{F}_{Q}$.
Define
\begin{equation} \label{eq:lattice-block-code}
  \eta_{\Delta} \colon \Delta(1_{L})^{\ast} \to \bigoplus_{j \in J} \Delta(j)^{\ast},
  \quad h \mapsto (\res{h}{\Delta(j)})_{j \in J}
  \quad\text{and}\quad
  \mathcal{C}_{\Delta} \coloneqq \Im \eta_{\Delta}.
\end{equation}
Each block of the codeword $\eta_{\Delta}(h)$ is the linear form
$\res{h}{\Delta(j)} \colon \Delta(j) \to \mathbb{F}_{Q}$.

\begin{theorem} \label{thm:lattice-block-correspondence}
  The map $\eta_{\Delta}$ identifies $\Delta(1_{L})^{\ast}$
  with $\mathcal{C}_{\Delta}$, and
  \begin{equation} \label{eq:lattice-block-rank}
    r_{\mathcal{C}_{\Delta}}(A) = \rho\left( \bigvee A \right)
    \quad \text{for every } A \subseteq J.
  \end{equation}
  For every $t \geq 0$, restriction of the components of
  $T \colon \widetilde{W} \to \mathbb{F}_{Q}^{t}$ to $\Delta(1_{L})$,
  followed by $\eta_{\Delta}$, gives a surjection
  $\Hom_{\mathbb{F}_{Q}}(\widetilde{W}, \mathbb{F}_{Q}^{t})
  \to \mathcal{C}_{\Delta}^{t}$ with
  fibres of size $Q^{t(\dim \widetilde{W} - \rho(1_{L}))}$.
  If $T$ corresponds to a tuple of codewords $(c_{1}, \dots, c_{t})$,
  then its associated flat
  $F \coloneqq \Delta^{\mathrm{R}}(\ker T \cap W)$ satisfies
  \begin{equation} \label{eq:lattice-block-zero-pattern}
    \left\{
      j \in J \bigmid
      \pi_{\{ j \}}(c_{i}) = 0 \text{ for all } i
    \right\} = J_{F}.
  \end{equation}
  Thus the common zero coordinates recover $F$
  by taking their join, and proper colourings
  correspond precisely to tuples of full joint block support.
\end{theorem}

\begin{proof}
  Join preservation gives $\Delta(1_{L}) = \sum_{j \in J} \Delta(j)$,
  so $\eta_{\Delta}$ is injective.
  The kernel of restriction to the coordinates in $A$
  is the annihilator of $\sum_{j \in A} \Delta(j) = \Delta(\bigvee A)$,
  proving \eqref{eq:lattice-block-rank}.
  Restriction from $\widetilde{W}$ to $\Delta(1_{L})$
  is surjective and has the asserted fibre size.
  Finally, all the components of $T$ vanish on $\Delta(j)$
  exactly when $j \leq F$, by adjunction.
  This proves \eqref{eq:lattice-block-zero-pattern};
  since $J$ generates $L$,
  $J_{F}$ is empty exactly when $F = 0_{L}$.
  The same argument includes $t = 0$,
  when the common zero set is all of $J$ and $F = 1_{L}$.
\end{proof}

For a partition model, the induced map from vertex colourings to codeword tuples has
fibres of size $Q^{t(\card{V}-\rho(1_{L}))}$.
For an $r$-uniform hypergraph with $r\geq2$, take $J$ to be the atoms
of its Boolean edge lattice.  Label differences from a fixed vertex in each
edge recover Alfarano's code up to blockwise linear isomorphism
\cite[Definition~4.10 and Proposition~4.15]{Alfarano2026Hypergraphic}.
Padding blocks to a common dimension also treats
non-uniform hypergraphs, as in \cite[Section~4.2]{Alfarano2026Hypergraphic}.
The use of a join-generating set is essential outside the atomistic case:
on the chain $L \coloneqq \{ 0 < a < 1 \}$, define
$\Delta \colon L \to \mathcal{L}_{Q}(\mathbb{F}_{Q}^{2})$ by
$\Delta(0) \coloneqq 0$,
$\Delta(a) \coloneqq \langle \mathbf{e}_{1} \rangle$ and
$\Delta(1) \coloneqq \mathbb{F}_{Q}^{2}$.
Restriction to the sole atom identifies the coordinate functional
$\mathbf{e}_{2}^{\ast} \colon \mathbb{F}_{Q}^{2} \to \mathbb{F}_{Q}$
with zero, although their associated flats are $a$ and $1$, respectively.

The converse identifies the compatibility
imposed by the joins of $L$.
For a block code $\mathcal{C} \leq \bigoplus_{j \in J} B_{j}$,
replace each $B_{j}$ by its projection image if necessary,
so that $\res{\pi_{\{ j \}}}{\mathcal{C}} \colon \mathcal{C} \to B_{j}$ is surjective.
Write $(\res{\pi_{\{ j \}}}{\mathcal{C}})^{\ast}\colon B_{j}^{\ast} \to \mathcal{C}^{\ast}$
for the dual of this restricted projection, and set
$U_{j} \coloneqq \Im\bigl( (\res{\pi_{\{j\}}}{\mathcal{C}})^{\ast} \bigr) \leq \mathcal{C}^{\ast}$.

\begin{proposition} \label{prop:block-code-lattice-compatibility}
  The following conditions are equivalent:
  \begin{enumerate}[label=\textup{(\arabic*)}]
    \item
      $r_{\mathcal{C}}(A)$ depends only on $\bigvee A$,
      for $A\subseteq J$;
    \item
      for every codeword $c \in \mathcal{C}$,
      the set of its zero coordinates is
      $J_{X}$ for some $X \in L$;
    \item
      the map $J \to \mathcal{L}_{Q}(\mathcal{C}^{\ast})$,
      $j \mapsto U_{j}$,
      extends to a join- and minimum-preserving map
      $\Delta_{\mathcal{C}} \colon L \to \mathcal{L}_{Q}(\mathcal{C}^{\ast})$.
  \end{enumerate}
  When these conditions hold,
  the extension is unique and is given by
  $\Delta_{\mathcal{C}}(X) = \sum_{j \in J_{X}} U_{j}$.
  The resulting code $\mathcal{C}_{\Delta_{\mathcal{C}}}$
  is identified with $\mathcal{C}$
  by the natural isomorphisms $U_{j}^{\ast} \cong B_{j}$.
\end{proposition}

\begin{proof}
For $A\subseteq J$, the space $\sum_{j\in A}U_{j}$ is the annihilator
of $\ker(\res{\pi_{A}}{\mathcal{C}})$ and has dimension
$r_{\mathcal{C}}(A)$.  Condition (1) is therefore equivalent to
\begin{equation} \label{eq:block-code-join-compatibility}
 \sum_{j\in A}U_{j}=\sum_{j\in J_{\bigvee A}}U_{j}
 \quad\text{for every } A \subseteq J,
\end{equation}
because the left side is contained in the right side.  By taking
annihilators, this says that vanishing on $A$ forces vanishing on
$J_{\bigvee A}$, which is equivalent to (2).
Under \eqref{eq:block-code-join-compatibility}, the proposed extension has
$\Delta_{\mathcal{C}}(j)=U_{j}$, by taking $A=\{j\}$, and preserves joins,
by taking $A=J_{X}\cup J_{Y}$; it also preserves the minimum.
Conversely, (3) implies
$\sum_{j\in A}U_{j}=\Delta_{\mathcal{C}}(\bigvee A)$, giving (1).
Join generation proves uniqueness.  Finally,
$\sum_{j\in J}U_{j}=\mathcal{C}^{\ast}$, since a codeword with every
coordinate zero is zero.  Under
$\mathcal{C}^{\ast\ast}\cong\mathcal{C}$ and $U_{j}^{\ast}\cong B_{j}$,
the restriction map $\mathcal{C}^{\ast\ast}\to U_{j}^{\ast}$ is precisely
coordinate projection, proving the last assertion.
\end{proof}

\subsection{Counting and the critical exponent}

\begin{definition} \label{def:chromatic-polynomial}
  For a chromatic system $\Gamma$ on $\mathcal{P} = (L, \rho)$,
  define the \emph{chromatic polynomial}
  $\chi_{\Gamma} \in \mathbb{Z}[z]$ by
  \begin{equation} \label{eq:chromatic-polynomial}
    \chi_{\Gamma}(z)
    \coloneqq
    \sum_{X \in L} \mu_{L}(0_{L}, X) z^{\deg\Gamma - \rho(X)}.
  \end{equation}
  For a prime power $Q$,
  define the \emph{critical exponent}
  (cf. \cite[Definition~4.6]{AlfaranoByrne2026}) by
  \begin{equation} \label{eq:critical-exponent}
    c(\mathcal{P}; Q)
    \coloneqq
    \min \left\{
      t \in \mathbb{Z}_{\geq 0} \bigmid
      P_{\mathcal{P}}(Q^{t}) > 0
    \right\},
  \end{equation}
  with value $\infty$ when the set is empty.
\end{definition}

Here $\chi_{\Gamma}$ is normalised by the degree of
the colouring system and counts its proper colourings,
whereas the polynomial of Bonin and Chun \cite[Definition~1.1]{BoninChun2020}
counts ordered decompositions of an integer polymatroid rank
into matroid ranks.

For a partition system, write
$\chi(\Gamma) \coloneqq \min \left\{ k \geq 1 \bigmid
  \text{$\Gamma$ has a proper $k$-colouring} \right\}$,
again with value $\infty$ if the set is empty.

Upper-sum M\"{o}bius inversion \eqref{eq:mobius-inversion}
gives the following counts from the defining axiom.

\begin{lemma} \label{prop:mobius-counting}
  Let $\Gamma$ be a chromatic system on $\mathcal{P} = (L, \rho)$.
  For $k \in \Parameters_{\Gamma}$ and $F \in L$,
  \begin{equation} \label{eq:associated-flat-count}
    \card{\left\{ \gamma \in \Colourings_{\Gamma}(k)
      \bigmid F_{\Gamma, k}(\gamma) = F \right\}}
    = \sum_{X \geq F} \mu_{L}(F, X) k^{\deg \Gamma - \rho(X)}.
  \end{equation}
  In particular,
  \begin{equation} \label{eq:proper-colouring-count}
    \chi_{\Gamma}(k)
    = \card{\left\{ \gamma \in \Colourings_{\Gamma}(k)
      \bigmid \text{$\gamma$ is proper} \right\}}
    \quad\text{and}\quad
    \chi_{\Gamma}(z) = z^{\deg\Gamma - \rho(1_{L})} P_{\mathcal{P}}(z).
  \end{equation}
  If $Q$ is a prime power and $Q^{t} \in \Parameters_{\Gamma}$
  for every $t \geq 0$, then
  \begin{equation} \label{eq:critical-colouring-form}
    c(\mathcal{P}; Q) =
    \min \left\{ t \geq 0 \bigmid \text{$\Gamma$ has a proper $Q^{t}$-colouring} \right\}.
  \end{equation}
  For a partition system with ordinary chromatic number $\chi(\Gamma)$,
  we have $c(\mathcal{P}; Q) = \lceil \log_{Q} \chi(\Gamma) \rceil$,
  with the convention that both sides are $\infty$
  when there is no proper colouring.
\end{lemma}

\begin{proof}
  For fixed $k$, define $g \colon L \to \mathbb{Z}_{\geq 0}$
  by letting $g(Y)$ count colourings with associated flat $Y$
  when $Y$ is a flat, and putting $g(Y) \coloneqq 0$ otherwise.
  The counting axiom gives $k^{\deg\Gamma - \rho(X)} = \sum_{Y \geq X} g(Y)$;
  upper-sum M\"{o}bius inversion at $F$ gives \eqref{eq:associated-flat-count},
  including zero for every non-flat $F$.
  Its case $F = 0_{L}$ counts proper colourings.
  Factoring $z^{\deg\Gamma - \rho(1_{L})}$ gives
  the second identity in \eqref{eq:proper-colouring-count},
  and hence \eqref{eq:critical-colouring-form}.
  In a partition system, a proper $k$-colouring remains proper
  after enlarging the colour set, which gives the last assertion.
\end{proof}

The full associated flat also permits comparisons between colourings.
The fibre formula counts pairs whose flats satisfy an inclusion.

\begin{corollary} \label{cor:coupled-pair-count}
Let $\Gamma$ be a chromatic system of degree $d$ on $(L,\rho)$, and let
$s,t\in\Parameters_{\Gamma}$.  The number of pairs
$(\gamma,\delta)\in\Colourings_{\Gamma}(s)\times\Colourings_{\Gamma}(t)$
such that $F_{\Gamma,s}(\gamma)\leq F_{\Gamma,t}(\delta)$ is
\begin{equation} \label{eq:coupled-pair-count}
 \sum_{X\leq Y}\mu_{L}(X,Y)\,
 s^{d-\rho(Y)}t^{d-\rho(X)}.
\end{equation}
\end{corollary}

\begin{proof}
For each $X\in L$, \eqref{eq:associated-flat-count} gives
$\sum_{Y\geq X}\mu_{L}(X,Y)s^{d-\rho(Y)}$ choices of $\gamma$ with
$F_{\Gamma,s}(\gamma)=X$, and the defining axiom gives $t^{d-\rho(X)}$
choices of $\delta$ with $X\leq F_{\Gamma,t}(\delta)$.
Summing over $X$ proves the formula, with non-flats contributing zero.
\end{proof}

For a simple graph $G=(V,E)$, take $L=2^{E}$ and the usual
component-partition model.  The associated flat of a vertex colouring is
its set of monochromatic edges.  For vertex colourings
$\gamma\colon V\to C$ and $\delta\colon V\to D$, with $C,D$ finite colour
sets, the inclusion in \Cref{cor:coupled-pair-count} says that, for every $uv\in E$,
$\gamma(u)=\gamma(v)$ implies $\delta(u)=\delta(v)$.
These are the coupled $2$-multicolourings of
\cite[Definition~3.1]{LazzaroWakefieldWeiss2025};
\eqref{eq:coupled-pair-count} gives their two-variable counting function
\cite[Theorem~1.10]{LazzaroWakefieldWeiss2025}.

Equation \eqref{eq:associated-flat-count} determines
the fibre cardinalities.
Thus systems $\Gamma$ and $\Gamma^{\prime}$
on the same $(L,\rho)$ with equal degrees and parameter sets
admit noncanonical bijections
$\Colourings_{\Gamma}(k) \to \Colourings_{\Gamma^{\prime}}(k)$
preserving associated flats for every common parameter $k$.
Every integral $L$-polymatroid admits an abstract system
for all sufficiently large integer parameters:
fix an integer $d \geq \rho(1_{L})$,
put $\mathcal{F} \coloneqq \Flats(\mathcal{P})$,
and, for $F \in \mathcal{F}$,
define the polynomial $g_{F,d} \in \mathbb{Z}[z]$ by
\begin{equation*}
  g_{F,d}(z) \coloneqq \sum_{\substack{G \in \mathcal{F} \\ G \geq F}}
  \mu_{\mathcal{F}}(F, G) z^{d - \rho(G)}.
\end{equation*}
Strict increase of rank on flats makes each $g_{F,d}$ monic,
hence positive at every sufficiently large integer $k$.
Assign $g_{F,d}(k)$ distinct colourings to each flat $F$.
M\"{o}bius inversion on $\mathcal{F}$ gives
$\sum_{G \in \mathcal{F},\, G \geq X} g_{G,d}(k)
= k^{d - \rho(\cl_{\mathcal{P}}(X))} = k^{d - \rho(X)}$,
verifying the counting axiom.
Realisation by a partition or linear model
is a separate requirement.

\begin{example} \label{ex:dowling-chromatic-system}
  Dowling's $q$-partition lattice $D_{n}(q)$ \cite{Dowling1973}
  gives a classical comparison of the two models.
  For a prime power $q$ and $n \geq 1$, let
  $(\mathbf{e}_{1}, \dots, \mathbf{e}_{n})$ be the standard basis of $\mathbb{F}_{q}^{n}$.
  Then $D_{n}(q)$ is realised as the lattice, ordered by inclusion,
  of subspaces spanned by subsets of
  \begin{equation*}
    \left\{ \mathbf{e}_{i} \bigmid 1 \leq i \leq n \right\}
    \cup
    \left\{ \mathbf{e}_{i} - a\mathbf{e}_{j} \bigmid
      1 \leq i < j \leq n,\ a \in \mathbb{F}_{q}^{\times} \right\}.
  \end{equation*}
  For $q = 2$ it is isomorphic to $\Pi_{n + 1}$.
  Closure under sums makes the inclusion
  $D_{n}(q) \to \mathcal{L}_{q}(\mathbb{F}_{q}^{n})$
  a linear model of $\mathcal{P} \coloneqq (D_{n}(q), \dim)$,
  inducing a chromatic system of degree $n$.
  A linear map $T \colon \mathbb{F}_{q}^{n} \to \mathbb{F}_{q}^{t}$
  is proper exactly when its columns are nonzero
  and pairwise non-proportional over $\mathbb{F}_{q}$.
  Choosing them successively recovers
  Dowling's characteristic polynomial:
  \begin{equation*}
    P_{\mathcal{P}}(z) = \prod_{i = 0}^{n - 1}\bigl( z - 1 - i(q - 1) \bigr).
  \end{equation*}
  For $q > 2$ and $n \geq 2$,
  the integer $k_{0} \coloneqq 2 + (n - 2)(q - 1)$ lies
  between the two largest roots, so $P_{\mathcal{P}}(k_{0})<0$.
  By \Cref{prop:mobius-counting}, a chromatic system
  of degree $d$ admitting this parameter would have
  $k_{0}^{d - n} P_{\mathcal{P}}(k_{0})$ proper colourings.
  Since partition systems admit every positive integer parameter,
  the standard rank has no partition model,
  although it has the linear model above with parameters $q^{t}$.
\end{example}

\Cref{prop:mobius-counting} recovers Whittle's colouring formula
for ordinary hypergraphs \cite{Whittle1992}.
For any linear model, Whittle's Critical Theorem
\cite[Theorem~3.1]{Whittle1994} applied to $(\Delta(j))_{j\in J}$
counts proper colourings at $Q^{t}$ for $t\geq1$.
At degree $\rho(1_{L})$, the lemma counts tuples of codewords in
$\mathcal{C}_{\Delta}$ with common zero set $J_{F}$.
The characteristic polynomial of the polymatroid $(2^{J}, r_{\mathcal{C}_{\Delta}})$
therefore equals $P_{\mathcal{P}}$:
inclusion--exclusion counts the same full-support tuples at every $Q^{t}$.
After padding, the polymatroid Critical Theorem also gives
these counts \cite[Theorem~3.10]{Alfarano2026Hypergraphic}.

Britz's extensions of the Critical Theorem \cite[Theorem~5 and Corollary~7]{Britz2005}
and their rank-metric analogues \cite[Theorems~4.3 and~6.5]{AlfaranoByrne2026}
count tuples and subcodes by support.
For vector rank-metric codes linear over an extension field,
\cite[Lemma~4.5]{GluesingLuerssenJany2025} gives
the corresponding M\"{o}bius-inversion formula
for the number of subcodes with a given rank support.
Passing to annihilators reverses the subspace order
and gives the form of \eqref{eq:flat-subcode-count} below.
The following applies the same M\"{o}bius argument and
the extended-weight-enumerator expansion \cite[Theorem~4]{JurriusPellikaan2009}
to each associated-flat fibre.

\begin{corollary} \label{cor:flat-subcode-count}
  Let $\Delta \colon L \to \mathcal{L}_{Q}(W)$ be
  a linear model of $\mathcal{P} = (L, \rho)$ over $\mathbb{F}_{Q}$,
  and put $m \coloneqq \rho(1_{L})$.
  For $F \in L$ and $0 \leq r \leq m$,
  let $A_{F,r}$ count the $r$-dimensional subcodes
  of $\mathcal{C}_{\Delta}$ with common zero set $J_{F}$,
  and define the polynomial $g_{F}\in\mathbb{Z}[z]$ by
  $g_{F}(z) \coloneqq \sum_{X \geq F} \mu_{L}(F, X) z^{m - \rho(X)}$.
  Then
  \begin{align}
    A_{F,r}
    &= \sum_{X \geq F} \mu_{L}(F, X) \qbinom{m - \rho(X)}{r}{Q},
    \label{eq:flat-subcode-count}\\
    g_{F}(z)
    &= \sum_{r = 0}^{m} A_{F, r} \prod_{j = 0}^{r - 1}(z - Q^{j}).
    \label{eq:flat-subcode-expansion}
  \end{align}
  Here $\qbinom{a}{r}{Q}$ counts the $r$-dimensional subspaces
  of $\mathbb{F}_{Q}^{a}$ and is zero for $r > a$;
  an empty product is one.
\end{corollary}

\begin{proof}
  Under $\mathcal{C}_{\Delta} \cong \Delta(1_{L})^{\ast}$
  from \Cref{thm:lattice-block-correspondence},
  the subcodes vanishing on $J_{X}$ are
  the subspaces of the annihilator of $\Delta(X)$,
  which has dimension $m - \rho(X)$.
  Thus M\"{o}bius inversion gives \eqref{eq:flat-subcode-count}.
  Each $r$-dimensional subcode has
  $\prod_{j = 0}^{r - 1}(Q^{t}-Q^{j})$ spanning ordered $t$-tuples.
  Summing over subcodes with common zero set $J_{F}$ gives
  \eqref{eq:flat-subcode-expansion} at every $z = Q^{t}$
  by \Cref{prop:mobius-counting},
  hence as a polynomial identity.
\end{proof}

The subspace argument behind the bounds in
\cite[Proposition~3.14 and Theorem~3.17]{Alfarano2026Hypergraphic}
can also use the colouring problem below a chosen nonzero flat.
This yields the following bound,
which can improve on taking only the minimum atomic rank into account.

\begin{proposition} \label{prop:critical-flat-bound}
  Let $\Delta \colon L \to \mathcal{L}_{Q}(W)$ be
  a linear model of $\mathcal{P} = (L, \rho)$
  with $\Delta(a) \neq 0$ for every $a \in \At(L)$.
  Let $X$ be a flat with some atom not below it, and put
  \begin{equation*}
    m_{X} \coloneqq
    \min\left\{ \rho(X \vee a) - \rho(X)
    \bigmid a \in \At(L),\, a \nleq X \right\}.
  \end{equation*}
  Write $c_{X}$ for the least codimension of a subspace of $\Delta(X)$
  containing none of the spaces $\Delta(a)$ for atoms $a \leq X$.
  Equivalently, $c_{X}$ is the critical exponent of
  the linear model on $\interval{0_{L}}{X}$.
  Then $m_{X} \geq 1$ and
  \begin{equation} \label{eq:critical-flat-bound}
    c(\mathcal{P}; Q) \leq c_{X} + \rho(1_{L}) - \rho(X) - m_{X} + 1.
  \end{equation}
\end{proposition}

\begin{proof}
  Put $W_{X} \coloneqq \Delta(X)$.
  Flatness gives $1 \leq m_{X} \leq \rho(1_{L}) - \rho(X)$.
  Take $K \leq W_{X}$ of codimension $c_{X}$
  containing none of the atomic spaces below $X$,
  and choose $T \leq \Delta(1_{L})$ of dimension $m_{X} - 1$
  with $T \cap W_{X} = 0$.
  Since $(K + T) \cap W_{X} = K$,
  those atomic spaces remain excluded.
  For $a \nleq X$, the image of $\Delta(a)$ modulo $W_{X}$
  has dimension $\rho(X \vee a) - \rho(X) \geq m_{X}$,
  whereas the image of $K + T$ has dimension $m_{X} - 1$.
  Thus no atomic space is contained in $K + T$.
  The quotient map $\Delta(1_{L}) \to \Delta(1_{L})/(K + T)$
  has target dimension $t \coloneqq \rho(1_{L}) - \rho(X) + c_{X} - m_{X} + 1$;
  identifying its target with $\mathbb{F}_{Q}^{t}$
  and extending the resulting linear map to
  $W \to \mathbb{F}_{Q}^{t}$ gives a proper linear colouring.
\end{proof}

For $L \neq \{ 0_{L} \}$, taking $X = 0_{L}$ gives
$c(\mathcal{P}; Q) \leq \rho(1_{L}) - \min_{a \in \At(L)}\rho(a) + 1$.
On a Boolean lattice,
suppose all atomic spaces have dimension $h \geq 1$ and
every $g - 1$ of them form a direct sum,
where $3 \leq g \leq \card{\At(L)}$.
Choose $X$ to consist of $g - 2$ atoms.
Then $X$ is a flat,
$\rho(X) = h(g - 2)$, $c_{X} = 1$, and $m_{X} = h$,
giving $c(\mathcal{P}; Q) \leq \rho(1_{L}) - h(g - 1) + 2$.
Taking $g$ to be the least number of atomic spaces
whose sum is not direct recovers \cite[Theorem~3.17]{Alfarano2026Hypergraphic}.

The refined bound can be sharp even when the dimension bound overestimates
the critical exponent by an arbitrarily large amount.

\begin{example} \label{ex:critical-flat-improvement}
  Over $\mathbb{F}_{Q}$, let $A$ have basis $(e_{1},e_{2})$, let $B$
  have dimension $b\geq1$, and set $W\coloneqq A\oplus B$.
  Represent the atoms of a Boolean lattice $L$ by the lines
  $\langle e_{1}\rangle$, $\langle e_{1}+e_{2}\rangle$ in the first summand
  and by the graph subspaces
  $\left\{(Sx,x)\bigmid x\in B\right\}$ as $S\colon B\to A$ ranges over
  all $\mathbb{F}_{Q}$-linear maps.
  There are $Q^{2b}$ such graphs, each of dimension $b$.
  Let $\Delta\colon L\to\mathcal{L}_{Q}(W)$ send each element to the sum
  of its atomic spaces.  Write $\rho\colon L\to\mathbb{Z}_{\geq0}$ for
  its rank function and $\mathcal{P}\coloneqq(L,\rho)$ for the induced
  polymatroid.  Its total rank is $b+2$.
  The two line atoms form a flat $X$, since every graph projects onto $B$,
  and $\rho(X)=2$, $c_{X}=1$ and $m_{X}=b$.
  Thus \eqref{eq:critical-flat-bound} gives $c(\mathcal{P};Q)\leq2$.

  A linear form $(f,g)\colon A\oplus B\to\mathbb{F}_{Q}$,
  with $f\colon A\to\mathbb{F}_{Q}$ and $g\colon B\to\mathbb{F}_{Q}$,
  that is nonzero on both lines has $f\neq0$.
  Choose $a\in A$ with $f(a)=1$ and define the linear map
  $S \colon B \to A$, $x \mapsto -g(x)a$.
  Then $(f,g)$ vanishes on the graph of $S$.
  Hence no single form is proper, and $c(\mathcal{P};Q)=2$.

  The dimension and probabilistic upper bounds of \cite[Proposition~3.14]{Alfarano2026Hypergraphic}
  give $b + 2$ and three, respectively.
  The latter uses $2Q^{-t} + Q^{2b}Q^{-bt} < 1$,
  which first holds at $t = 3$:
  at $t = 2$ the left side is $1 + 2Q^{-2} > 1$,
  whereas at $t = 3$ it is $Q^{-b} + 2Q^{-3} \leq 3/4 < 1$.
  Alfarano's spread example also gives an unbounded gap from the dimension
  bound, with all atomic spaces of the same dimension
  \cite[Example~3.18]{Alfarano2026Hypergraphic}.  In the present family,
  the bound from $X$ is sharp for every $b$, including $b>1$, when the
  atomic spaces have dimensions $1$ and $b$.
  For $Q = 2$ and $b = 2$,
  the sixteen graphs and two lines give
  a rank-four example with critical exponent two 
  and the comparison bounds four and three.

  The characteristic polynomial of this family can also be computed explicitly:
  \begin{equation}
    P_{\mathcal{P}}(z)
    =(z-1)\left[(Q-1)(z^{b}-Q^{b})
                +(z-Q)(z^{b}-Q^{2b})\right].
    \label{eq:critical-flat-improvement-polynomial}
  \end{equation}
  To see this, fix $t\geq2$ and put $z\coloneqq Q^{t}$.
  Since $\Delta(1_{L})=W$, \Cref{prop:mobius-counting} identifies
  $P_{\mathcal{P}}(Q^{t})$ with the number of proper linear maps
  $T\colon A\oplus B\to\mathbb{F}_{Q}^{t}$.
  Write $T(a,x)=T_{A}(a)+T_{B}(x)$ for $a\in A$ and $x\in B$, where
  $T_{A}\colon A\to\mathbb{F}_{Q}^{t}$ and
  $T_{B}\colon B\to\mathbb{F}_{Q}^{t}$ are linear.
  The map $T$ vanishes on the graph of some linear map
  $S\colon B\to A$ if and only if
  $\Im T_{B}\leq\Im T_{A}$: vanishing means
  $T_{A}\circ S=-T_{B}$, and the converse follows by choosing
  preimages under $T_{A}$ of the negatives of the $T_{B}$-images
  of a basis of $B$.
  Requiring $T_{A}$ to be nonzero on both specified lines gives
  $(z-1)(Q-1)$ choices of rank one and $(z-1)(z-Q)$ choices of rank two,
  by counting the images of the basis $(e_{1},e_{1}+e_{2})$.
  For a fixed $T_{A}$ of rank $r\in\{1,2\}$, there are
  $z^{b}-Q^{rb}$ choices of $T_{B}$ whose image is not contained in
  $\Im T_{A}$.
  Summing these counts proves
  \eqref{eq:critical-flat-improvement-polynomial} at every $z=Q^{t}$
  with $t\geq2$, and hence as a polynomial identity.
  In particular,
  \begin{equation*}
    P_{\mathcal{P}}(1)=P_{\mathcal{P}}(Q)=0,
    \qquad
    P_{\mathcal{P}}(Q^{2})
      =(Q^{2}-1)(Q-1)(Q^{2b}-Q^{b})>0,
  \end{equation*}
  recovering the critical exponent computed above.
\end{example}
 
\section{Partition-valued constraints and rank bounds}
\label{sec:partition-constraints}

We specify vertex incidence in the partition model by assigning vertex sets
to the atoms of a finite atomistic lattice.  Join preservation makes
incidence compatible with the lattice structure.  This recovers ordinary
hypergraphs and graphs on Boolean lattices, but imposes severe restrictions
on two-vertex constraints over subspace lattices.

\subsection{\texorpdfstring{$L$}{L}-hypergraphs and
  \texorpdfstring{$L$}{L}-graphs}

Let $L$ be a finite atomistic lattice and let $V$ be a nonempty finite set.
For $S\subseteq V$, denote by $\pi_{S}\in\Pi(V)$ the partition whose only
possible non-singleton block is $S$; thus $\pi_{S}=\widehat 0$ when
$\card{S}\leq1$.  Given a map $\psi\colon\At(L)\to2^{V}$, define
\begin{equation} \label{eq:incidence-partition-map}
 \pi_{\psi} \colon L \to \Pi(V),
 \qquad
 X \mapsto \bigvee_{\substack{a\in\At(L)\\a\leq X}}\pi_{\psi(a)}.
\end{equation}

\begin{definition}
\label{def:L-hypergraph}
An \emph{$L$-hypergraph} is a triple $H=(V,L,\psi)$ for which
$\pi_{\psi}$ is join-preserving.  It is an \emph{$L$-graph} if
$\card{\psi(a)}\leq2$ for every $a\in\At(L)$, and is \emph{non-degenerate} if
$\card{\psi(a)}\geq2$ for every atom.
\end{definition}

Join preservation is a genuine condition: atoms below $X\vee Y$ need not
lie below $X$ or $Y$, and their incidence sets may therefore create
additional identifications in $\pi_{\psi}(X\vee Y)$.

For an $L$-hypergraph $H=(V,L,\psi)$, define the rank function
$\rho_{H}\colon L\to\mathbb{Z}_{\geq0}$ by
$\rho_{H}(X)\coloneqq r_{\Pi(V)}(\pi_{\psi}(X))$, and set
$\mathcal{P}_{H}\coloneqq(L,\rho_{H})$.
The partition model in \Cref{sec:chromatic-systems} gives the integral
$L$-polymatroid $\mathcal{P}_{H}$ a chromatic system $\Gamma_{H}$ of degree
$\card{V}$.  At parameter $k$, let $C$ be the chosen colour set, so
$\card{C}=k$.  A colouring $\gamma\colon V\to C$ is proper precisely when
it is nonconstant on $\psi(a)$ for every $a\in\At(L)$.  Indeed,
$\pi_{\psi}(a)=\pi_{\psi(a)}\leq V/{\sim_{\gamma}}$ holds exactly when
$\gamma$ is constant on $\psi(a)$.  In particular, an empty or singleton
incidence set gives an unsatisfiable atomic condition.

For $L=2^{E_{0}}$, the atoms are singletons and
\eqref{eq:incidence-partition-map} sends unions to joins for every incidence
map $E_{0}\to2^{V}$.  Thus, $2^{E_{0}}$-hypergraphs are precisely ordinary
hypergraphs with labelled edge set $E_{0}$, allowing empty and singleton
edges and repeated incidence sets.  The non-degenerate
$2^{E_{0}}$-graphs are loopless multigraphs.

For two-vertex incidence sets, join preservation has the following graphic
interpretation.  Let
$\psi\colon\At(L)\to\binom V2$, and let $G_{\psi}$ be the loopless
multigraph with labelled edge set $\At(L)$ in which $a$ has endpoints
$\psi(a)$.  Define the closure operator
$\cl_{L}\colon2^{\At(L)}\to2^{\At(L)}$ by
$\cl_{L}(A)\coloneqq\left\{a\in\At(L)\bigmid a\leq\bigvee A\right\}$,
and write $\cl_{G_{\psi}}\colon2^{\At(L)}\to2^{\At(L)}$ and
$r_{G_{\psi}}\colon2^{\At(L)}\to\mathbb{Z}_{\geq0}$ for graphic closure
and graphic rank, respectively.

\begin{proposition}
\label{prop:graphic-closure-criterion}
The triple $H=(V,L,\psi)$ is a non-degenerate $L$-graph if and only if
\begin{equation} \label{eq:graphic-closure-criterion}
 \cl_{L}(A)\subseteq\cl_{G_{\psi}}(A)
 \qquad\text{for every }A\subseteq\At(L).
\end{equation}
When this holds, $\pi_{\psi}(X)$ is the component partition of the spanning
subgraph with edge set $\left\{a\in\At(L)\bigmid a\leq X\right\}$, and
\begin{equation*}
 \rho_{H}(X)=r_{G_{\psi}}\bigl(\left\{a\in\At(L)\bigmid a\leq X\right\}\bigr).
\end{equation*}
\end{proposition}

\begin{proof}
For $A\subseteq\At(L)$, the join of the edge partitions indexed by $A$
is the component partition of $(V,A)$.  Thus, for each atom $b\in\At(L)$,
\begin{equation*}
 \pi_{\psi(b)}\leq\bigvee_{a\in A}\pi_{\psi(a)}
 \iff
 b\in\cl_{G_{\psi}}(A).
\end{equation*}
Since $L$ is atomistic, $\pi_{\psi}$ preserves joins precisely when
$\pi_{\psi(b)}\leq\bigvee_{a\in A}\pi_{\psi(a)}$ for every
$A\subseteq\At(L)$ and every $b\in\cl_{L}(A)$.  By the displayed
equivalence, this is precisely the stated inclusion of closures.  The
last assertion is the equality between component-partition rank and
graphic rank.
\end{proof}

\subsection{Rank bounds and classification over subspace lattices}

Let $E$ be a finite-dimensional $\mathbb{F}_{q}$-space.  For
$L=\mathcal{L}_{q}(E)$, the operator $\cl_{L}$ is the closure operator of the
projective-geometry matroid on $\mathbb{P}(E)$.  Thus,
\Cref{prop:graphic-closure-criterion} requires the graphic closure of a
non-degenerate $L$-graph to contain this projective closure.  The following
theorem bounds the total rank and classifies the atomic partition
constraints, including the degenerate cases.
Its local obstruction also occurs in Wild's study of cover-preserving
lattice embeddings into partition lattices \cite[Section~2D]{Wild2018};
here the maps may identify atoms or send them to the minimum.  Under the
difference-space map
$\Diff_{\mathbb{F}_{q},V}\colon\Pi(V)\to
\mathcal{L}_{q}(\ZeroSum{\mathbb{F}_{q}}{V})$, a non-discrete atomic constraint
$\pi_{\{u,v\}}$ becomes the root line
$\mathbb{F}_{q}(\mathbf{e}_{u}-\mathbf{e}_{v})$.

\begin{theorem}
\label{thm:two-vertex-classification}
Let $E$ satisfy $\dim_{\mathbb{F}_{q}}E\geq1$, set
$L\coloneqq\mathcal{L}_{q}(E)$, and let $H=(V,L,\psi)$ be an $L$-graph.  Then
\begin{equation} \label{eq:root-line-rank-bound}
 \rho_{H}(E)\leq
 \begin{cases}
  1,&q>2,\\
  2,&q=2.
 \end{cases}
\end{equation}
If $q>2$, all non-discrete atomic partition constraints
$\pi_{\psi(p)}$ are equal.

If $q=2$, the set of non-discrete atomic constraints either has at most
one element or consists of the three edge partitions of a triangle on
some distinct $u,v,w\in V$.  In the latter case, identify these three
partitions with the nonzero vectors of $\mathbb{F}_{2}^{2}$ and the discrete
partition with zero.  The labels of $\pi_{\psi(\langle x\rangle)}$, for
$x\neq0$, then extend to a surjective linear map
$f\colon E\to\mathbb{F}_{2}^{2}$.

If $H$ is non-degenerate, either all atomic incidence sets are the same
two-element set, or $q=2$, $\dim E=2$, and the three atomic incidence sets
are the three edges of a triangle.
\end{theorem}

\begin{proof}
The assertion is immediate when $\dim E=1$, so assume $\dim E\geq2$.
Let $P\leq E$ be two-dimensional.  Any two distinct points $p,r\leq P$
span $P$, and join preservation gives
\begin{equation} \label{eq:line-pair-join}
 \pi_{\psi}(P)=\pi_{\psi(p)}\vee\pi_{\psi(r)},
\end{equation}
independently of the pair.  This partition has rank at most two.  If its
rank is two, none of the $q+1$ atomic constraints on $P$ is discrete and
no two are equal, since either possibility would contradict
\eqref{eq:line-pair-join}.  A rank-two partition has either one block of
size three or two blocks of size two; it has, respectively, three or two
partition atoms below it.  Hence, $q+1\leq3$, so this case can occur only
when $q=2$.

Suppose first that $q>2$.  Every projective line therefore has image of
rank at most one.  Any two non-discrete atomic constraints on that line
must be equal.  Since any two distinct points of $\mathbb{P}(E)$ span a
line, all non-discrete constraints are equal, proving the first bound and
the stated classification.

Now let $q=2$.  Two distinct edge labels cannot be disjoint: otherwise
their join is a rank-two partition with two two-element blocks, whose only
partition atoms are those two labels, whereas the third point of their
projective line must carry a non-discrete label distinct from both by
\eqref{eq:line-pair-join}.  Thus, all distinct labels pairwise intersect.
If two occur, write them as $\{u,v\}$ and $\{u,w\}$.  The third point on
their projective line must then carry $\{v,w\}$.  No further two-element
set can meet all three triangle edges unless it is one of them.  The total
partition rank is therefore at most two.

In the triangle case, define $f\colon E\to\mathbb{F}_{2}^{2}$ by the stated
labels and $f(0)\coloneqq0$.  For $x,y\in E$, \eqref{eq:line-pair-join} gives
$f(x+y)=f(x)+f(y)$ whenever the labels differ or are both zero.
If $f(x)=f(y)=a\neq0$, the same identity gives $f(x+y)\in\{0,a\}$.
Suppose $f(x+y)=a$ and choose $z\in E$ with label $b\notin\{0,a\}$.
Then $f\bigl( (x + y) + z \bigr) = a + b$, whereas $f\bigl( y + (x + z) \bigr) = a + (a + b)=b$, a contradiction.
Thus $f$ is linear, and all three nonzero labels occur, so it is surjective.
The partition constraints therefore descend to the triangle on
$E/\ker f\cong\mathbb{F}_{2}^{2}$.
For non-degenerate $H$, no nonzero vector has label zero; hence $\ker f=0$
and $\dim E=2$, proving the final assertion.
\end{proof}

Both bounds are attained: use one fixed pair for $q>2$, and, for $q=2$,
label the three projective points of $\mathbb{F}_{2}^{2}$ by the three edges of a
triangle.
The restriction is a consequence of two-vertex atomic constraints, as the
following contrasting example shows.

\begin{example}
\label{ex:large-rank-L-hypergraph}
Let $E\coloneqq\mathbb{F}_{q}^{n}$ and $V\coloneqq\{0,1,\ldots,n\}$.  Define the coordinate
support map $\supp\colon E\to2^{\{1,\ldots,n\}}$ and the incidence map
$\psi\colon\mathbb{P}(E)\to2^{V}$ by
\begin{equation*}
 \supp(x)\coloneqq\left\{i\in\{1,\ldots,n\}\bigmid x_{i}\neq0\right\},
 \qquad
 \psi(\langle x\rangle)\coloneqq\{0\}\cup\supp(x)\quad(x\neq0).
\end{equation*}
The map $\psi$ is well-defined because
$\supp(\lambda x)=\supp(x)$ for every $\lambda\in\mathbb{F}_{q}^{\times}$.
Moreover,
\begin{equation*}
 \bigcup_{x\in U+W}\supp(x)
 =\bigcup_{x\in U}\supp(x)\ \cup\!
  \bigcup_{x\in W}\supp(x),
\end{equation*}
so $\pi_{\psi}\colon\mathcal{L}_{q}(E)\to\Pi(V)$ preserves joins and defines
an $\mathcal{L}_{q}(E)$-hypergraph $H\coloneqq(V,\mathcal{L}_{q}(E),\psi)$.
All nontrivial blocks of $\pi_{\psi}(U)$ contain the root vertex $0$, and hence
\begin{equation*}
 \rho_{H}(U)=\card{\bigcup_{x\in U}\supp(x)},
 \qquad \rho_{H}(E)=n.
\end{equation*}
Thus, higher-arity atomic constraints allow unbounded rank.
\end{example}

\begin{remark}
A \emph{subspace partition} of an $\mathbb{F}_{q}$-space $W$ is a family of
nonzero subspaces whose nonzero vectors partition $W\setminus\{0\}$.
Akman and Sissokho prove that these partitions, ordered by refinement,
form a lattice $\SP_{q}(W)$ \cite[Theorem~1]{AkmanSissokho2012}.  This makes
$\SP_{q}(W)$ a natural candidate for a subspace analogue of an ordinary
partition lattice.  Its minimum is the point partition $\mathbb{P}(W)$.
Projectivising each member gives the injective map
\begin{equation*}
 \mathbb{P}_{\ast}\colon\SP_{q}(W)\to\Pi(\mathbb{P}(W)),
 \qquad
 \mathcal{A}\mapsto\left\{\mathbb{P}(X)\bigmid X\in\mathcal{A}\right\}.
\end{equation*}
It preserves and reflects the refinement order and preserves meets, but it
does not preserve joins in general.  Indeed, let $T\leq W$ have dimension
three, and let $T^{\prime},T^{\prime\prime}<T$ be distinct two-dimensional
subspaces.  For each nonzero subspace $X\leq W$, let
\begin{equation*}
  \pi^{(q)}_{X}
  \coloneqq \{X\}\cup\left\{p\in\mathbb{P}(W)\bigmid p\nleq X\right\}
  \in\SP_{q}(W).
\end{equation*}
This is the subspace partition whose only possible block of dimension greater
than one is $X$, and
$\mathbb{P}_{\ast}(\pi^{(q)}_{X})=\pi_{\mathbb{P}(X)}$.  Now
$\pi^{(q)}_{T^{\prime}}\wedge\pi^{(q)}_{T^{\prime\prime}}=\mathbb{P}(W)$ and
$\pi^{(q)}_{T^{\prime}}\vee\pi^{(q)}_{T^{\prime\prime}}=\pi^{(q)}_{T}$ in
$\SP_{q}(W)$.  In contrast, the
non-singleton block of
$\mathbb{P}_{\ast}(\pi^{(q)}_{T^{\prime}})
 \vee\mathbb{P}_{\ast}(\pi^{(q)}_{T^{\prime\prime}})$ is only
$\mathbb{P}(T^{\prime})\cup\mathbb{P}(T^{\prime\prime})$, a proper subset of
$\mathbb{P}(T)$.
The composite
$r_{\Pi(\mathbb{P}(W))}\circ\mathbb{P}_{\ast}\colon
\SP_{q}(W)\to\mathbb{Z}_{\geq0}$ is also not submodular, since
\begin{gather*}
  r_{\Pi(\mathbb{P}(W))}\!\left( \mathbb{P}_{\ast}\bigl( \pi^{(q)}_{T^{\prime}} \bigr) \right)
  = r_{\Pi(\mathbb{P}(W))}\!\left( \mathbb{P}_{\ast} \bigl( \pi^{(q)}_{T^{\prime\prime}} \bigr) \right) = q,\\
  r_{\Pi(\mathbb{P}(W))}\!\left( \mathbb{P}_{\ast}\bigl( \pi^{(q)}_{T} \bigr) \right) = q^{2}+q,
  \qquad
  r_{\Pi(\mathbb{P}(W))}\!\left(\mathbb{P}_{\ast}\bigl( \mathbb{P}(W) \bigr) \right) = 0,
\end{gather*}
and $2q<q^{2}+q$.
\end{remark}

The subspace-partition lattice also has an intrinsic obstruction to being
a flat lattice.

\begin{proposition}
\label{prop:subspace-partition-flat-obstruction}
If $\dim_{\mathbb{F}_{q}}W\geq4$, then $\SP_{q}(W)$ is not graded:
its maximal chains do not all have the same length.  Consequently, it is
isomorphic to the flat lattice of neither a matroid nor a $q$-matroid.
\end{proposition}

\begin{proof}
First suppose that $\dim W=4$.  Choose a flag $U_{2}<U_{3}<W$ with
$\dim U_{i}=i$.  Then
\begin{equation} \label{eq:flag-subspace-partition-chain}
 \mathbb{P}(W)\lessdot\pi^{(q)}_{U_{2}}
 \lessdot\pi^{(q)}_{U_{3}}\lessdot\{W\}
\end{equation}
is a maximal chain of length three, where $\lessdot$ denotes a cover.
The first cover follows because a two-dimensional space partitions only
into itself or its points.  For each remaining step, the distinguished
block is a hyperplane in the next larger block.  An intermediate partition
cannot enlarge that hyperplane without taking the whole larger block;
any other block inside the larger block must be disjoint from the
hyperplane and hence have dimension at most one.  This proves both covers.

To obtain a longer chain, write $W=A\oplus B$ with $\dim A=\dim B=2$.
Choose an isomorphism $f\colon A\to B$ and put
$D\coloneqq\left\{a+f(a)\bigmid a\in A\right\}$.
The planes $A,B,D$ have pairwise zero intersection.  Starting from
$\mathbb{P}(W)$, successively replace the points of $A$, then those of
$B$, then those of $D$, by the corresponding plane block.
These are three strict coarsenings, and the resulting partition is still
strictly below $\{W\}$.  Extending this chain to a maximal chain gives
length at least four, proving non-gradedness.

If $\dim W>4$, choose a four-dimensional $U\leq W$.  Adjoining all points
outside $U$ identifies $\SP_{q}(U)$ with the interval
$\interval{\mathbb{P}(W)}{\pi^{(q)}_{U}}$ in $\SP_{q}(W)$.
Since every interval of a graded lattice is graded, the conclusion
follows.  Finally, matroid flat lattices are graded, as are $q$-matroid
flat lattices \cite[Corollary~3.11]{ByrneEtAl2023}.
\end{proof}

The dimension threshold is sharp: $\SP_{q}(W)$ has height zero, one or two
when $\dim W=1,2$ or $3$, respectively, and is graded in each case.
Indeed, in dimension three every proper non-discrete partition has exactly
one two-dimensional block, since two such blocks would intersect.
The obstruction does not extend to general integral polymatroids: every
finite lattice is isomorphic to the flat lattice of an integral
polymatroid \cite[Proposition~2.6]{Gustafson2023}.

The difference-space map of \Cref{lem:difference-spaces} offers another
passage from partition constraints to linear incidence data: it preserves
joins, the minimum, and rank.  The next section retains join and minimum
preservation while allowing incidence spaces beyond the images of partitions.
 
\section{Incidence-space \texorpdfstring{$q$}{q}-hypergraphs}
\label{sec:q-hypergraphs}

The rank bounds in \Cref{thm:two-vertex-classification}
show that partition constraints on at most two vertices
cannot yield unbounded rank over subspace lattices.
We now allow general incidence spaces
in the zero-sum space on a labelled vertex set.
This permits unbounded total rank
even when every atomic incidence space is one-dimensional.
These coordinates give a vertex-colouring interpretation
in which common translations preserve properness;
difference spaces link it to the partition model.

Fix a finite extension $\mathbb{F}_{Q}/\mathbb{F}_{q}$,
an $\mathbb{F}_{q}$-space $E$,
and a nonempty finite vertex set $V$.

\subsection{Incidence spaces}

\begin{definition} \label{def:q-hypergraph}
  An \emph{incidence-space $q$-hypergraph over $\mathbb{F}_{Q}$}
  is a triple $H = (V, E, \Delta)$,
  where $E$ is a finite-dimensional $\mathbb{F}_{q}$-space
  and $\Delta \colon \mathcal{L}_{q}(E) \to
  \mathcal{L}_{Q}\bigl( \ZeroSum{\mathbb{F}_{Q}}{V} \bigr)$
  preserves joins and the minimum.
  The points $p \in \mathbb{P}(E)$ index the $q$-hyperedges,
  and $\Delta(p)$ is the \emph{atomic incidence space} at $p$.
\end{definition}

This differs from the $q$-ary graphs of Ceria and Jurrius \cite{CeriaJurrius2026}:
there, projective points are vertices and two-dimensional subspaces are edges,
whereas here $V$ is a set of vertices
and the projective points of $E$ index linear incidence constraints.

Since $\mathcal{L}_{q}(E)$ is atomistic,
every incidence-space $q$-hypergraph satisfies
\begin{equation} \label{eq:incidence-space-sum}
  \Delta(U) = \sum_{\substack{p \in \mathbb{P}(E) \\ p \leq U}} \Delta(p)
  \quad\text{for all } U \leq E.
\end{equation}
Join preservation can therefore be tested on projective lines.

\begin{proposition} \label{prop:join-preservation-criterion}
  Let $\Delta \colon \mathcal{L}_{q}(E) \to
  \mathcal{L}_{Q}\bigl( \ZeroSum{\mathbb{F}_{Q}}{V} \bigr)$ satisfy
  \eqref{eq:incidence-space-sum}.  Then $\Delta$ preserves joins if and only if
  \begin{equation} \label{eq:join-preservation-criterion}
    \Delta(s) \leq \Delta(p) + \Delta(r),
  \end{equation}
  whenever $p, r \in \mathbb{P}(E)$ are distinct
  and $s \in \mathbb{P}(p + r)$.
\end{proposition}

\begin{proof}
  Join preservation gives
  $\Delta(s) \leq \Delta(p + r) = \Delta(p) + \Delta(r)$.
  Conversely, let $s = \langle x \rangle \leq U + W$
  and write $x = u + w$.
  If $u = 0$, $w = 0$, or
  $\langle u \rangle = \langle w \rangle$,
  then $\Delta(s)$ is already contained in $\Delta(U)$ or $\Delta(W)$.
  Otherwise, \eqref{eq:join-preservation-criterion} gives
  \begin{equation*}
    \Delta(s) \leq \Delta\bigl( \langle u \rangle \bigr) + \Delta \bigl( \langle w \rangle \bigr)
    \leq
    \Delta(U) + \Delta(W).
  \end{equation*}
  Summing over $s\leq U + W$ gives
  $\Delta(U + W) \leq \Delta(U) + \Delta(W)$.
  The reverse inclusion follows from
  \eqref{eq:incidence-space-sum},
  since $U, W \leq U + W$.
\end{proof}

\begin{definition} \label{def:q-graph}
  For $m \geq 1$, call $H$ \emph{$m$-bounded} if
  $\dim_{\mathbb{F}_{Q}} \Delta(p) \leq m$ for every $p \in \mathbb{P}(E)$.
  An \emph{incidence-space $q$-graph} is a $1$-bounded incidence-space $q$-hypergraph,
  and it is \emph{non-degenerate} if every atomic incidence space is one-dimensional.
\end{definition}

For an incidence-space $q$-graph, $\Delta$ is a morphism of projective
lattices in the sense of Faure and Fr\"olicher
\cite[Definition~4.1.1]{FaureFrolicher1993}.
The zero-sum coordinates on $V$ give this morphism a vertex-colouring
interpretation.

\begin{example} \label{ex:partial-spread-hypergraph}
  Set $q \coloneqq 2$ and $Q \coloneqq 2$, and use the presentation
  $\mathbb{F}_{8} = \mathbb{F}_{2}[\alpha]/\langle \alpha^{3} + \alpha + 1 \rangle$.
  Regard $E \coloneqq \mathbb{F}_{8}$ as a three-dimensional $\mathbb{F}_{2}$-space,
  and put $V \coloneqq \mathbb{F}_{8}^{\times}$ and $Z \coloneqq \ZeroSum{\mathbb{F}_{2}}{V}$.
  Thus, $\card{V} = 7$ and $\dim_{\mathbb{F}_{2}} Z = 6$.
  Write $\Tr_{\mathbb{F}_{8}/\mathbb{F}_{2}} \colon \mathbb{F}_{8} \to \mathbb{F}_{2}$
  for the field trace, and define
  \begin{equation*}
    J \colon \mathbb{F}_{8}^{2} \to Z,
    \quad
    (a, b) \mapsto \left(\Tr_{\mathbb{F}_{8}/\mathbb{F}_{2}}(av+bv^{3})\right)_{v\in V}.
  \end{equation*}
  This map is $\mathbb{F}_{2}$-linear and takes values in $Z$ because cubing
  permutes $V$ and
  $\sum_{v \in V}v = \sum_{v \in V} v^{3} = 0$.
  If $J(a, b) = 0$, then
  \begin{equation*}
    aX + a^{2}X^{2} + bX^{3} + a^{4}X^{4} + b^{4}X^{5} + b^{2}X^{6}
  \end{equation*}
  vanishes at all seven elements of $V$.
  Its degree is at most six,
  so it is the zero polynomial and $a = b = 0$.
  Hence, $J$ is an isomorphism.

  We construct an incidence map
  $\Delta \colon \mathcal{L}_{2}(E) \to \mathcal{L}_{2}(Z)$.
  For $x \in \mathbb{F}_{8}^{\times}$,
  let $p_{x} \coloneqq \mathbb{F}_{2}x \in \mathbb{P}(E)$,
  $W_{x} \coloneqq \left\{(a, xa) \bigmid a \in \mathbb{F}_{8} \right\} \leq \mathbb{F}_{8}^{2}$,
  and $\Delta(p_{x}) \coloneqq J(W_{x})$.
  The points $p_{x}$ are distinct and exhaust $\mathbb{P}(E)$, and
  $W_{x} \cap W_{y} = 0$ for $x \neq y$.
  Thus, the three-dimensional spaces $\Delta(p_{x})$ and $\Delta(p_{y})$ are complementary in $Z$.
  Extend the atomic assignment to all subspaces by
  \begin{equation*}
    \Delta(U) \coloneqq \sum_{\substack{x \in \mathbb{F}_{8}^{\times} \\ p_{x} \leq U}} \Delta(p_{x})
    \quad\text{for all } U \leq E.
  \end{equation*}
  The complementarity just proved verifies the criterion in
  \Cref{prop:join-preservation-criterion};
  hence, $H_{\mathrm{ps}} \coloneqq (V, E, \Delta)$ is a $3$-bounded incidence-space $2$-hypergraph.
  The projectivisations of its seven atomic incidence spaces
  form a partial plane spread in $\PG(Z) \cong \PG(5, 2)$.
\end{example}

\subsection{Rank and vertex colourings}

For an incidence-space $q$-hypergraph $H=(V,E,\Delta)$, define its rank function
$\rho_{H}\colon\mathcal{L}_{q}(E)\to\mathbb{Z}_{\geq0}$ and associated
polymatroid by
\begin{equation} \label{eq:q-hypergraph-rank}
  \rho_{H}(U)\coloneqq\dim_{\mathbb{F}_{Q}}\Delta(U)
  \quad\text{and}\quad
  \mathcal{P}_{H} \coloneqq (\mathcal{L}_{q}(E),\rho_{H}).
\end{equation}

The linear construction of \Cref{sec:chromatic-systems}
makes $\mathcal{P}_{H}$ an integral $\mathcal{L}_{q}(E)$-polymatroid
and gives a matroidal presentation via $\Delta$
in the projective-geometry matroid
on the projective points of $\ZeroSum{\mathbb{F}_{Q}}{V}$.
For $U, W \leq E$, join preservation and monotonicity give
\begin{equation*}
  \Delta(U + W) = \Delta(U) + \Delta(W),
  \quad\text{and}\quad
  \Delta(U \cap W) \leq \Delta(U) \cap \Delta(W).
\end{equation*}
The dimension formula therefore gives the submodularity defect explicitly:
\begin{equation} \label{eq:incidence-submodular-defect}
  \rho_{H}(U) + \rho_{H}(W) - \rho_{H}(U + W) - \rho_{H}(U \cap W)
  = \dim_{\mathbb{F}_{Q}}
    \frac{\Delta(U) \cap \Delta(W)}{\Delta(U \cap W)}
  \geq 0.
\end{equation}
Thus, $\rho_{H}$ is modular if and only if $\Delta$ preserves meets.
If $H$ is $m$-bounded, then $\rho_{H}(p) \leq m$ at every projective point,
so $(E,\rho_{H})$ is a $(q, m)$-polymatroid;
in particular, an incidence-space $q$-graph determines a $q$-matroid.

For $H_{\mathrm{ps}}$ in \Cref{ex:partial-spread-hypergraph},
the complementarity of distinct atomic incidence spaces gives
\begin{equation} \label{eq:partial-spread-rank}
  \rho_{H_{\mathrm{ps}}}(U)
  = 3 \min \{ \dim_{\mathbb{F}_{2}} U, 2 \}.
\end{equation}

\begin{example} \label{ex:full-rank-q-graph}
  Let $E \coloneqq \mathbb{F}_{q}^{n}$,
  let $V \coloneqq \{ 0, 1, \dots, n \}$,
  and let
  \begin{equation*}
    T \colon E_{Q} \to \ZeroSum{\mathbb{F}_{Q}}{V},
    \quad
    (x_{1}, \dots, x_{n}) \mapsto
    \sum_{i=1}^{n} x_{i}(\mathbf{e}_{i} - \mathbf{e}_{0}).
  \end{equation*}
  Define $\Delta \colon \mathcal{L}_{q}(E) \to
  \mathcal{L}_{Q}\bigl( \ZeroSum{\mathbb{F}_{Q}}{V} \bigr)$,
  $U \mapsto T(U_{Q})$.
  The isomorphism $T$ makes $H \coloneqq (V, E, \Delta)$
  a non-degenerate incidence-space $q$-graph
  with $\rho_{H}(U) = \dim_{\mathbb{F}_{q}} U$,
  so the total rank $n$ is arbitrary.
  When $n$ exceeds the bound in \Cref{thm:two-vertex-classification},
  this incidence-space $q$-graph does not arise from
  a partition-valued $\mathcal{L}_{q}(E)$-graph
  through $\Diff_{\mathbb{F}_{Q}, V}$.
\end{example}

Vertex colourings test the atomic incidence spaces by linear extension.
For an integer $t \geq 0$,
a vertex colouring $\gamma \colon V \to \mathbb{F}_{Q}^{t}$
has linear extension
$\widetilde{\gamma} \colon \mathbb{F}_{Q}^{V} \to \mathbb{F}_{Q}^{t}$
and is \emph{proper} if
\begin{equation} \label{eq:q-hypergraph-proper-colouring}
 \Delta(p) \nleq \ker \widetilde{\gamma}
 \qquad\text{for every } p \in \mathbb{P}(E).
\end{equation}
If $H$ is an incidence-space $q$-graph and
$\Delta(p) = \mathbb{F}_{Q} h_{p} \neq 0$,
this condition at $p$ is
\begin{equation*}
  \sum_{v \in V}(h_{p})_{v} \gamma(v) \neq 0.
\end{equation*}
Since every incidence vector has coordinate sum zero,
common translations preserve properness
for any incidence-space $q$-hypergraph.

For a binary colouring $\gamma \colon V \to \mathbb{F}_{2}$ of $H_{\mathrm{ps}}$,
define $a_{\gamma}, b_{\gamma} \in \mathbb{F}_{8}$ as
\begin{equation*}
  a_{\gamma} \coloneqq \sum_{v \in V} \gamma(v)v,
  \quad\text{and}\quad
  b_{\gamma} \coloneqq \sum_{v \in V} \gamma(v)v^{3},
\end{equation*}
and let $\lambda_{\gamma} \coloneqq \res{\widetilde\gamma}{Z} \colon Z \to \mathbb{F}_{2}$.
Then
$\lambda_{\gamma}\bigl( J(a, b) \bigr) = \Tr_{\mathbb{F}_{8}/\mathbb{F}_{2}}(aa_{\gamma} + bb_{\gamma})$.
By non-degeneracy of the trace pairing,
$\lambda_{\gamma}$ annihilates $\Delta(p_{x}) = J(W_{x})$
precisely when $a_{\gamma} + xb_{\gamma} = 0$.
Consequently, $\gamma$ is proper if and only if
\begin{equation} \label{eq:partial-spread-proper-binary}
  (a_{\gamma} = 0 \text{ and } b_{\gamma} \neq 0)
  \quad\text{or}\quad
  (a_{\gamma} \neq 0 \text{ and } b_{\gamma} = 0).
\end{equation}

Apply \eqref{eq:linear-chromatic-system}
with ambient space $\mathbb{F}_{Q}^{V}$ and $W = \Delta(E)$
to obtain a chromatic system $\Gamma_{H}$ of degree $\card{V}$
with properness given by \eqref{eq:q-hypergraph-proper-colouring}.
Its associated-flat map $F_{\Gamma_{H}, Q^{t}} \colon
(\mathbb{F}_{Q}^{t})^{V} \to \Flats(\mathcal{P}_{H})$
is given by \eqref{eq:linear-associated-flat} with $T = \widetilde{\gamma}$;
here $\Delta^{\mathrm{R}} \colon \mathcal{L}_{Q}\bigl( \Delta(E) \bigr) \to \mathcal{L}_{q}(E)$
is the right adjoint of the corestricted incidence map
$\Delta \colon \mathcal{L}_{q}(E) \to \mathcal{L}_{Q}\bigl( \Delta(E) \bigr)$.
Writing $\chi_{H} \coloneqq \chi_{\Gamma_{H}}$ and $P_{H} \coloneqq P_{\mathcal{P}_{H}}$,
\Cref{prop:mobius-counting} gives
\begin{align}
  \chi_{H}(Q^{t})
    &= \card{\left\{ \gamma \colon V \to \mathbb{F}_{Q}^{t}
      \bigmid \gamma \text{ is proper} \right\}},
    \label{eq:q-hypergraph-colouring-count} \\
  \chi_{H}(z)
    &= z^{\card{V} - \rho_{H}(E)} P_{H}(z).
    \label{eq:q-hypergraph-normalisation}
\end{align}
If $\Delta(p) = 0$ for some point,
no proper colouring exists and both polynomials vanish.

For $H_{\mathrm{ps}}$, the subspace counts and M\"{o}bius values in $\mathcal{L}_{2}(E)$,
together with \eqref{eq:partial-spread-rank}, give
\begin{equation*}
  P_{H_{\mathrm{ps}}}(z)
  = z^{6} - 7z^{3} + 7 \cdot 2 - 8 = (z^{3} - 1)(z^{3} - 6).
\end{equation*}
Let $\mathbf{1}_{V} \in \mathbb{F}_{2}^{V}$ be the constant-one colouring.
The dot product and componentwise trace pairing identify $Z^{\ast}$
with $\mathbb{F}_{2}^{V}/\langle \mathbf{1}_{V} \rangle$
and $(\mathbb{F}_{8}^{2})^{\ast}$ with $\mathbb{F}_{8}^{2}$, respectively.
Under these identifications, the dual map $J^{\ast} \colon Z^{\ast} \to (\mathbb{F}_{8}^{2})^{\ast}$
is represented by the isomorphism from
$\mathbb{F}_{2}^{V}/\langle \mathbf{1}_{V} \rangle$ to $\mathbb{F}_{8}^{2}$
given by $[\gamma] \mapsto (a_{\gamma}, b_{\gamma})$.
Thus
\eqref{eq:partial-spread-proper-binary} gives $14$ proper translation
classes, each of size two, and $28$ proper binary colourings.  For $t\geq0$,
\begin{equation} \label{eq:partial-spread-evaluations}
  P_{H_{\mathrm{ps}}}(2^{t}) = (2^{3t} - 1)(2^{3t} - 6),
  \quad\text{and}\quad
  \chi_{H_{\mathrm{ps}}}(2^{t}) = 2^{t}(2^{3t} - 1)(2^{3t} - 6).
\end{equation}
For a finite-geometric description,
identify $\mathbb{Z}/7\mathbb{Z}$ with $V$ via $i \mapsto \alpha^{i}$.
The $28$ supports are the sets $\left\{\alpha^{i} \bigmid i \in D + j \right\}$,
where $D \in \{ \{ 0, 1, 3 \}, \{ 0, 1, 5 \} \}$ and $j \in \mathbb{Z}/7\mathbb{Z}$,
and their complements.
When the support of $\gamma$ has exponent set $D+j$ with $D=\{0,1,3\}$,
the relation $1+\alpha+\alpha^{3}=0$ gives $a_{\gamma}=0$.
For $D=\{0,1,5\}$, the cubes of the support elements have exponent set
$\{0,1,3\}+3j$, so $b_{\gamma}=0$.
These colourings are nonconstant, so injectivity of the dual map
forces the other component to be nonzero.
The count above shows that these are all the proper supports.
For either choice of $D$, every pair of residues lies in exactly one translate $D + j$,
so the seven translates form the lines of a Fano plane.

\subsection{Incidence-space images of partition models}

\begin{proposition} \label{prop:incidence-space-realisation}
  Let $G = (V, \mathcal{L}_{q}(E), \psi)$
  be a partition-valued $\mathcal{L}_{q}(E)$-hypergraph,
  with partition map $\pi_{\psi}$.
  Then the composite
  \begin{equation*}
    \Delta_{G} \colon \mathcal{L}_{q}(E) \xrightarrow{\pi_{\psi}} \Pi(V) \xrightarrow{\Diff_{\mathbb{F}_{Q},V}}
    \mathcal{L}_{Q}(\ZeroSum{\mathbb{F}_{Q}}{V})
  \end{equation*}
  defines an incidence-space $q$-hypergraph
  $G^{\mathrm{inc}} \coloneqq (V, E, \Delta_{G})$.
  It has the same rank function as $G$, and
  \begin{equation} \label{eq:partition-atomic-incidence-space}
    \Delta_{G}(p)
    = \Diff_{\mathbb{F}_{Q}, V}(\pi_{\psi(p)})
    = \left\langle
        \mathbf{e}_{u} - \mathbf{e}_{v}
        \bigmid
        u, v \in \psi(p)
      \right\rangle_{\mathbb{F}_{Q}}.
  \end{equation}
  With colour set $\mathbb{F}_{Q}^{t}$ at each parameter $Q^{t}$,
  the partition chromatic system of $G$ and $\Gamma_{G^{\mathrm{inc}}}$
  have the same associated-flat maps
  and proper colourings at parameters $Q^{t}$,
  and the same chromatic polynomial.

  Conversely, an incidence-space $q$-hypergraph is of this form
  if and only if each $\Delta(p)$ equals
  $\Diff_{\mathbb{F}_{Q}, V}(\pi_{S_{p}})$
  for some $S_{p} \subseteq V$.
  In particular, the incidence-space images of $\mathcal{L}_{q}(E)$-graphs
  are precisely the incidence-space $q$-graphs
  whose atomic incidence spaces are zero or root lines.
\end{proposition}

\begin{proof}
  The forward assertions follow by composing $\pi_{\psi}$
  with the injective, rank-preserving,
  join- and minimum-preserving map $\Diff_{\mathbb{F}_{Q}, V}$
  from \Cref{lem:difference-spaces}.
  The finite-field comparison following \eqref{eq:vertex-linear-compatibility},
  applied to the partition map $\pi_{\psi}$,
  proves the assertion about the restricted chromatic systems.

  For the converse,
  choose $S_{p}$ with $\Delta(p) = \Diff_{\mathbb{F}_{Q}, V}(\pi_{S_{p}})$
  and define $\psi \colon \mathbb{P}(E) \to 2^{V}$
  by $\psi(p) \coloneqq S_{p}$.
  Then
  \begin{equation*}
    \Diff_{\mathbb{F}_{Q}, V}(\pi_{\psi}(U))
    = \sum_{p \leq U} \Diff_{\mathbb{F}_{Q}, V}(\pi_{S_{p}})
    = \Delta(U).
  \end{equation*}
  Join preservation of $\Delta$ and injectivity of $\Diff_{\mathbb{F}_{Q},V}$
  imply that $\pi_{\psi}$ preserves joins.
  Finally, $\Diff_{\mathbb{F}_{Q},V}(\pi_{S})$ is zero for $\card{S} \leq 1$,
  is a root line for $\card{S} = 2$,
  and has dimension at least two for $\card{S} \geq 3$.
\end{proof}

The last correspondence is not a bijection of incidence data:
a zero atomic space cannot distinguish an empty incidence set from a singleton.
A nonzero root line, by contrast,
determines its unordered pair of vertices.
 
\section{Boundary representations and coboundary codes}
\label{sec:rank-metric-codes}

We use the tensor formalism for rank-metric codes developed in
\cite[Sections~3 and~4]{BNRS2019} and the geometric system viewpoint for
column-nondegenerate matrix codes in
\cite[Theorem~3.6]{AlfaranoBorelloNeri2026}.  In the non-degenerate vector case, the
correspondence with $q$-systems is due to Randrianarisoa
\cite[Theorem~2]{Randrianarisoa2020}.  Motivated by these code--system
correspondences, we ask whether a single bilinear map on the scalar-extended
edge space and a parameter space can realise all the prescribed incidence
spaces and, if so, how the vertex colourings appear in the resulting
coboundary code.

Throughout this section, write $Q=q^{s}$ with $s\geq1$ and let
$H=(V,E,\Delta)$ be an incidence-space $q$-hypergraph over $\mathbb{F}_{Q}$,
with $\Delta \colon \mathcal{L}_{q}(E) \to \mathcal{L}_{Q}\bigl( \ZeroSum{\mathbb{F}_{Q}}{V} \bigr)$,
using the scalar-extension notation of \Cref{sec:preliminaries}.

\subsection{Boundary representations and an evaluation criterion}

\begin{definition}
\label{def:boundary-representation}
A \emph{boundary representation of $H$} consists of a finite-dimensional
$\mathbb{F}_{Q}$-space $R$ together with an $\mathbb{F}_{Q}$-linear map
\begin{equation}
 \partial\colon E_{Q}\otimes_{\mathbb{F}_{Q}}R
 \to \ZeroSum{\mathbb{F}_{Q}}{V}
 \label{eq:boundary-map}
\end{equation}
such that
\begin{equation}
 \partial(U_{Q}\otimes R)=\Delta(U)
 \quad\text{for every }U\leq E.
 \label{eq:boundary-realisation}
\end{equation}
We call $H$ \emph{boundary-representable} if it has a boundary representation.
\end{definition}

The parameter space may need to be large even when all nonzero incidence
spaces are the same line.

\begin{example} \label{ex:minimum-boundary-parameter}
Let $V\coloneqq\{0,1\}$, set $w\coloneqq\mathbf{e}_{1}-\mathbf{e}_{0}
\in\ZeroSum{\mathbb{F}_{Q}}{V}$, and suppose
$n\coloneqq\dim_{\mathbb{F}_{q}}E>0$.
Define $\Delta\colon\mathcal{L}_{q}(E)\to
\mathcal{L}_{Q}(\ZeroSum{\mathbb{F}_{Q}}{V})$ by $\Delta(0)\coloneqq0$
and $\Delta(U)\coloneqq\mathbb{F}_{Q}w$ for $U\neq0$.
This is the incidence-space model of the fixed-pair example following
\Cref{thm:two-vertex-classification}.  Its boundary representations satisfy
\begin{equation*}
 \min_{(R,\partial)}\dim_{\mathbb{F}_{Q}}R
 =\left\lceil\frac{n}{s}\right\rceil.
\end{equation*}
Indeed, an $\mathbb{F}_{Q}$-linear map $A\colon E_{Q}\to R^{\ast}$ determines
a boundary map by $\partial(z\otimes b)\coloneqq A(z)(b)w$ for
$z\in E_{Q}$ and $b\in R$, and every boundary map has this form.
It realises $\Delta$ precisely when the restriction
$\res{A}{E}\colon E\to R^{\ast}$ is injective, which requires
$n\leq s\dim_{\mathbb{F}_{Q}}R$.
Conversely, this inequality permits an $\mathbb{F}_{q}$-linear injection
$E\to R^{\ast}$; its $\mathbb{F}_{Q}$-linear extension gives the required
boundary map.  In particular, for $Q=q$ and $n>1$, this model is
boundary-representable but has no boundary representation with
$\dim_{\mathbb{F}_{Q}}R=1$.
\end{example}

The classification in \Cref{thm:two-vertex-classification} also settles
boundary representability for partition-valued graphs over subspace lattices.

\begin{corollary}
\label{cor:partition-graph-boundary}
The incidence-space image over $\mathbb{F}_{Q}$ of every partition-valued
$\mathcal{L}_{q}(E)$-graph is boundary-representable.
\end{corollary}

\begin{proof}
Let $H=(V,E,\Delta)$ be the incidence-space image of a partition-valued
$\mathcal{L}_{q}(E)$-graph, and write
$Z\coloneqq\ZeroSum{\mathbb{F}_{Q}}{V}$.  We construct a parameter
space $R$ and a boundary map $\partial\colon E_{Q}\otimes R\to Z$.
If $\Delta(E)=0$, take $R\coloneqq0$ and $\partial\coloneqq0$.
Otherwise, \Cref{thm:two-vertex-classification} gives two cases.

In the fixed-pair case, join preservation gives a largest subspace
$K\leq E$ with $\Delta(K)=0$.  Thus, $\Delta(U)=0$ precisely when
$U\leq K$, and every other value is the same root line.
The construction in \Cref{ex:minimum-boundary-parameter}, applied to $E/K$
with this root line, gives a boundary map
$\partial_{0}\colon(E/K)_{Q}\otimes R\to Z$.
Pulling it back along the scalar-extended quotient map
$\pi_{Q}\colon E_{Q}\to(E/K)_{Q}$ gives the required $\partial$.

In the triangle case, $q=2$; let $u,v,w\in V$ be the three triangle
vertices.  Label the edges
$\{u,v\},\{u,w\},\{v,w\}$ by $(1,0),(0,1),(1,1)$, respectively.
The classification gives a linear map $f\colon E\to\mathbb{F}_{2}^{2}$;
let $f_{Q}\colon E_{Q}\to\mathbb{F}_{Q}^{2}$ be its scalar extension.
Define the linear embedding $j\colon\mathbb{F}_{Q}^{2}\to Z$ by
$j(a,b)\coloneqq a(\mathbf{e}_{v}-\mathbf{e}_{u})
+b(\mathbf{e}_{w}-\mathbf{e}_{u})$.
Take $R\coloneqq\mathbb{F}_{Q}$.  For $x\in E_{Q}$ and $\lambda\in R$, set
$\partial(x\otimes\lambda)\coloneqq\lambda\,j(f_{Q}(x))$.
Its images agree with $\Delta$ at every point,
hence at every subspace by join preservation.
\end{proof}

For $H_{\mathrm{ps}}$ of \Cref{ex:partial-spread-hypergraph}, take
$R\coloneqq\mathbb{F}_{8}$ over $\mathbb{F}_{2}$ and use the isomorphism
$J\colon\mathbb{F}_{8}^{2}\to Z$ from that example.  The bilinear map
$E\times R\to Z$, $(x,y)\mapsto J(xy,x^{2}y)$, induces
\begin{equation*}
  \partial \colon E \otimes_{\mathbb{F}_{2}} R \to Z,
  \quad
  x \otimes y \mapsto J(xy, x^{2}y).
\end{equation*}
For $x\neq0$, substituting $a\coloneqq xy$ gives
$\partial(p_{x}\otimes_{\mathbb{F}_{2}}R)=J(W_{x})=\Delta(p_{x})$.
Summing over the points below $U$ proves \eqref{eq:boundary-realisation}.

For any boundary representation, write
\begin{equation}
  \bar{\partial} \colon E_{Q} \otimes R \twoheadrightarrow \Delta(E),
  \quad z \mapsto \partial(z),
  \label{eq:corestricted-boundary-map}
\end{equation}
for the corestriction to its image.

Since $\Delta$ is determined by its atomic values,
\eqref{eq:boundary-realisation} is equivalent to
\begin{equation*}
 \partial(\mathbb{F}_{Q}x\otimes R)=\Delta(\langle x\rangle)
 \quad\text{for every }x\in E\setminus\{0\}.
\end{equation*}
We therefore collect the linear maps compatible with the atomic incidence
spaces and test whether their values at each nonzero $x\in E$
span $\Delta(\langle x\rangle)$.

\begin{definition}
\label{def:compatible-linear-maps}
Among the $\mathbb{F}_{Q}$-linear maps
$T\colon E_{Q}\to\ZeroSum{\mathbb{F}_{Q}}{V}$, the compatible maps form the space
\begin{equation}
 \mathcal{S}(H)\coloneqq
 \left\{T\bigmid
 T(x)\in\Delta(\langle x\rangle)
 \text{ for every }x\in E\setminus\{0\}\right\}.
 \label{eq:compatible-map-space}
\end{equation}
For $0\neq x\in E$, let
$\ev_{x}\colon\mathcal{S}(H)\to\Delta(\langle x\rangle)$ send $T$ to $T(x)$.
\end{definition}

Evaluation combines the compatible maps into the linear map
\begin{equation}
 \ev\colon E_{Q}\otimes\mathcal{S}(H)\to\ZeroSum{\mathbb{F}_{Q}}{V},
 \qquad x\otimes T\mapsto T(x).
 \label{eq:evaluation-boundary}
\end{equation}
The following criterion determines when the evaluation map realises $\Delta$.

\begin{theorem}
\label{thm:evaluation-criterion}
The incidence-space $q$-hypergraph $H$ is boundary-representable if and only if every
evaluation map $\ev_{x}\colon\mathcal{S}(H)\to\Delta(\langle x\rangle)$,
for $0\neq x\in E$, is surjective.
In that case, $(\mathcal{S}(H),\ev)$ is a boundary representation.
Every boundary representation $(R,\partial)$ determines a unique
$\mathbb{F}_{Q}$-linear map
$\theta_{\partial}\colon R\to\mathcal{S}(H)$ making the diagram
\begin{equation*}
 \begin{tikzcd}[column sep=large, row sep=large]
  E_{Q}\otimes R
    \arrow[r, "\partial"]
    \arrow[d, "{\id_{E_{Q}}\otimes\theta_{\partial}}"']
  & \ZeroSum{\mathbb{F}_{Q}}{V} \\
  E_{Q}\otimes\mathcal{S}(H) \arrow[ur, "\ev"']
 \end{tikzcd}
\end{equation*}
commute, where $\id_{E_{Q}}\colon E_{Q}\to E_{Q}$ is the identity.
\end{theorem}

\begin{proof}
  Suppose that $(R, \partial)$ is a boundary representation.
  For $b \in R$,
  the map $T_{b} \colon E_{Q} \to \ZeroSum{\mathbb{F}_{Q}}{V}$ defined by
  $T_{b}(x) \coloneqq \partial(x \otimes b)$ belongs to $\mathcal{S}(H)$.
  The assignment $\theta_{\partial}(b)\coloneqq T_{b}$ is linear and satisfies
  $\ev\bigl( x \otimes \theta_{\partial}(b) \bigr) = \partial(x \otimes b)$,
  so the diagram commutes.
  This equality determines every value of $\theta_{\partial}(b)$,
  proving uniqueness.
  For each $x \in E \setminus \{ 0 \}$,
  \begin{equation*}
    \ev_{x}\bigl( \theta_{\partial}(R) \bigr)
    = \left\{ T_{b}(x) \bigmid b \in R \right\}
    = \Delta\bigl( \langle x \rangle \bigr).
  \end{equation*}
  Thus, every evaluation map is surjective.
  Conversely, if all the evaluation maps are surjective,
  take $R \coloneqq \mathcal{S}(H)$ and use \eqref{eq:evaluation-boundary}.
  Its image on $\mathbb{F}_{Q}x \otimes R$ is $\Delta\bigl( \langle x \rangle \bigr)$;
  summing over the points below $U$ and applying \eqref{eq:incidence-space-sum}
  gives \eqref{eq:boundary-realisation}.
\end{proof}

Even when $H$ is not boundary-representable,
the images of evaluation give the greatest boundary-representable
incidence map contained pointwise in $\Delta$.

\begin{theorem}
  \label{thm:maximal-boundary-representable-incidence}
  Define
  \begin{equation}
    \widehat{\Delta} \colon \mathcal{L}_{q}(E)
    \to \mathcal{L}_{Q} \bigl( \ZeroSum{\mathbb{F}_{Q}}{V} \bigr),
    \quad
    U \mapsto \ev\bigl( U_{Q}\otimes\mathcal{S}(H) \bigr).
    \label{eq:evaluation-incidence-map}
  \end{equation}
  Then $\widehat{H}\coloneqq(V,E,\widehat{\Delta})$
  is an incidence-space $q$-hypergraph.  It has boundary representation
  $(\mathcal{S}(H),\ev)$ and satisfies
  $\widehat{\Delta}(U) \leq \Delta(U)$ for every $U \leq E$.
  If an incidence map
  $\Delta^{\prime} \colon \mathcal{L}_{q}(E) \to
  \mathcal{L}_{Q}\bigl( \ZeroSum{\mathbb{F}_{Q}}{V} \bigr)$ satisfies
  $\Delta^{\prime}(U) \leq \Delta(U)$ for every $U \leq E$
  and $(V,E,\Delta^{\prime})$ admits a boundary representation,
  then $\Delta^{\prime}(U) \leq \widehat{\Delta}(U)$
  for every $U \leq E$.
  In particular, $H$ is boundary-representable
  if and only if $\widehat{\Delta}=\Delta$.
\end{theorem}

\begin{proof}
  Scalar extension and tensoring preserve sums,
  so $\widehat{\Delta}$ preserves joins and the minimum.
  Every compatible linear map
  $T \colon E_{Q} \to \ZeroSum{\mathbb{F}_{Q}}{V}$
  sends $U_{Q}$ into $\Delta(U)$:
  the space $U_{Q}$ is spanned over $\mathbb{F}_{Q}$
  by vectors $x\in U$, and compatibility gives
  $T(x) \in \Delta(\langle x\rangle) \leq \Delta(U)$ for $x \neq 0$.
  Thus $\widehat{\Delta}(U) \leq \Delta(U)$.
  The space $\mathcal{S}(H)$ is finite-dimensional, and
  $(\mathcal{S}(H),\ev)$ is a boundary representation of $\widehat{H}$
  by construction.

  Let $(R^{\prime}, \partial^{\prime})$ be
  a boundary representation of $(V, E, \Delta^{\prime})$,
  with $\partial^{\prime} \colon E_{Q} \otimes R^{\prime} \to \ZeroSum{\mathbb{F}_{Q}}{V}$.
  For each $b \in R^{\prime}$, the linear map
  $T_{b}^{\prime} \colon E_{Q} \to \ZeroSum{\mathbb{F}_{Q}}{V}$,
  $x \mapsto \partial^{\prime}(x\otimes b)$ belongs to $\mathcal{S}(H)$,
  since $\Delta^{\prime} \bigl( \langle x \rangle \bigr) \leq \Delta \bigl( \langle x \rangle \bigr)$
  for $0 \neq x \in E$.
  Hence, for every $U \leq E$,
  \begin{equation*}
    \Delta^{\prime}(U)
    = \partial^{\prime}(U_{Q} \otimes R^{\prime})
    \leq \ev\bigl( U_{Q} \otimes \mathcal{S}(H) \bigr)
    = \widehat{\Delta}(U).
  \end{equation*}
  The final assertion follows by taking $\Delta^{\prime} = \Delta$
  in this maximality statement
  and using the boundary representation of $\widehat{H}$.
\end{proof}

\Cref{thm:evaluation-criterion,thm:maximal-boundary-representable-incidence}
are finite-dimensional algebraic counterparts of the correspondence
between operator spaces and subspace maps reviewed in
\cite[Section~1]{KatavolosTodorov2003} for complex Hilbert spaces.
Passing from $\Delta$ to $\mathcal{S}(H)$
selects the linear maps compatible with $\Delta$.
For each subspace $U \leq E$,
the sum of their images on $U_{Q}$ is $\widehat{\Delta}(U)$.
These are the Op and Map constructions of that correspondence, respectively.
Boundary representability means precisely that
their composite recovers $\Delta$.
The maximality statement expresses the order property that
every boundary-representable incidence map below $\Delta$
is generated by maps already contained in $\mathcal{S}(H)$.

When $Q = q$ and $(R, \partial)$ is a boundary representation,
let $\mathcal{S}_{0} \coloneqq \left\{ T_{b} \bigmid b \in R \right\}$,
with $T_{b}$ as in the proof of \Cref{thm:evaluation-criterion}.
Then $\mathcal{S}(H)$ is the \emph{algebraic reflexive closure}
of $\mathcal{S}_{0}$:
it consists of the linear maps
$T \colon E \to \ZeroSum{\mathbb{F}_{q}}{V}$ satisfying
$T(x) \in \left\{ T_{b}(x) \bigmid b \in R \right\}$
for every $x \in E$ \cite[Section~1]{deSeguinsPazzis2014}.
For $Q \neq q$, compatibility tests only the base-field vectors $x \in E$.

To express a boundary representation $(R, \partial)$ in matrix form,
choose a basis $(e_{1}, \dots, e_{n})$
of $E$ over $\mathbb{F}_{q}$ and bases of $\ZeroSum{\mathbb{F}_{Q}}{V}$
and $R$ over $\mathbb{F}_{Q}$,
of dimensions $d$ and $r$, respectively.
Let $A_{i} \in \Mat_{d \times r}(\mathbb{F}_{Q})$
represent the maps $R \to \ZeroSum{\mathbb{F}_{Q}}{V}$,
$b \mapsto \partial(e_{i} \otimes b)$.
The boundary condition becomes
\begin{equation}
  \Delta\bigl(\langle x \rangle\bigr)
  = \Im(x_{1}A_{1} + \dots + x_{n}A_{n}),
  \qquad
  x = \sum_{i = 1}^{n} x_{i} e_{i} \neq 0,
  \quad
  x_{i} \in \mathbb{F}_{q}.
  \label{eq:matrix-pencil-criterion}
\end{equation}
Conversely, matrices of this type for some $r \geq 0$
define a boundary representation with $R \coloneqq \mathbb{F}_{Q}^{r}$.

The following example shows that boundary representability
depends on the incidence map, not only on its rank function.

\begin{example} \label{ex:non-boundary-representable}
  Let $q = Q \geq 4$, let $\dim_{\mathbb{F}_{q}} E = 2$,
  and let $\card{V} = 3$.
  Choose a bijection $\varphi \colon \mathbb{P}(E) \to
  \mathbb{P}\bigl( \ZeroSum{\mathbb{F}_{q}}{V} \bigr)$
  that is not projectively linear:
  after identifying the two projective lines,
  fix three points and transpose two others.
  A projectivity fixing three points is the identity,
  so this choice has the required property.
  For $q = 4$,
  this permutation is induced by Frobenius
  after a choice of coordinates;
  the required boundary representation is linear,
  not merely semilinear.
  Define $\Delta \colon \mathcal{L}_{q}(E) \to
  \mathcal{L}_{q}\bigl( \ZeroSum{\mathbb{F}_{q}}{V} \bigr)$
  by $\Delta(0) \coloneqq 0$,
  $\Delta(p) \coloneqq \varphi(p)$ for each point $p$,
  and $\Delta(E) \coloneqq \ZeroSum{\mathbb{F}_{q}}{V}$.
  Every bijection between the atoms of
  these rank-two subspace lattices extends to a lattice isomorphism.
  Thus $\Delta$ preserves both joins and meets,
  and $H$ is a non-degenerate incidence-space $q$-graph
  with modular rank.

  Let $T \colon E \to \ZeroSum{\mathbb{F}_{q}}{V}$ be a nonzero compatible map.
  If $T$ has rank two, its induced projectivity agrees with $\varphi$,
  contrary to the choice of $\varphi$.
  If $T$ has rank one,
  all points outside $\mathbb{P}(\ker T)$ have the same image line,
  contrary to the injectivity of $\varphi$.
  Hence, $\mathcal{S}(H) = 0$,
  and \Cref{thm:evaluation-criterion} shows that
  $H$ is not boundary-representable.
  Nevertheless $\rho_{H}(U) = \dim_{\mathbb{F}_{q}} U$,
  so its underlying $q$-matroid is the representable free
  rank-two $q$-matroid.
  In contrast, \Cref{ex:full-rank-q-graph} with $n = 2$
  is boundary-representable and has the same underlying $q$-matroid.
\end{example}

For a general incidence-space $q$-hypergraph
$H = (V, E, \Delta)$ over $\mathbb{F}_{Q}$,
boundary representability is unchanged
by extending the incidence field
while keeping $E$ and its base-field subspace lattice fixed.
Indeed, let $K/\mathbb{F}_{Q}$ be a finite extension,
and identify $\ZeroSum{K}{V}$ with
$\ZeroSum{\mathbb{F}_{Q}}{V} \otimes_{\mathbb{F}_{Q}} K$
by coordinatewise scalar extension.
Define $\Delta_{K} \colon \mathcal{L}_{q}(E) \to
\mathcal{L}_{K}\bigl( \ZeroSum{K}{V} \bigr)$,
$U \mapsto \Delta(U) \otimes_{\mathbb{F}_{Q}} K$,
and put $H_{K} \coloneqq (V, E, \Delta_{K})$.
The compatibility conditions on a linear map
$T \colon E_{Q} \to \ZeroSum{\mathbb{F}_{Q}}{V}$
are finitely many homogeneous linear equations over $\mathbb{F}_{Q}$.
Their solution space commutes with scalar extension,
giving the natural identification
\begin{equation*}
  \mathcal{S}(H_{K}) \cong \mathcal{S}(H) \otimes_{\mathbb{F}_{Q}} K.
\end{equation*}
For each $x \in E \setminus \{ 0 \}$, the evaluation map
$\mathcal{S}(H_{K}) \to \Delta_{K}\bigl( \langle x \rangle \bigr)$
is the scalar extension of
$\ev_{x} \colon \mathcal{S}(H) \to \Delta\bigl( \langle x \rangle \bigr)$,
so one is surjective if and only if the other is.
By \Cref{thm:evaluation-criterion},
$H_{K}$ is boundary-representable if and only if $H$ is.
In particular, the obstruction in \Cref{ex:non-boundary-representable}
persists under every finite extension of the incidence field.
The minimum parameter dimension can nevertheless decrease under such an
extension, as \Cref{ex:minimum-boundary-parameter} shows.

\subsection{The coboundary code and its rank support}

Fix a boundary representation $(R,\partial)$
and its corestriction
$\bar{\partial} \colon E_{Q} \otimes R \to \Delta(E)$
from \eqref{eq:corestricted-boundary-map}.
Dualising it gives an injection
\begin{equation*}
  \bar{\partial}^{\ast} \colon \Delta(E)^{\ast}
  \hookrightarrow (E_{Q} \otimes R)^{\ast}
  \cong \Hom_{\mathbb{F}_{Q}}(E_{Q}, R^{\ast}).
\end{equation*}

\begin{definition} \label{def:boundary-code}
  The \emph{coboundary code of $(R,\partial)$} is
  the rank-metric code
  \begin{equation}
    \mathcal{C}_{\partial}
    \coloneqq \Im(\bar\partial^{\ast})
    \leq \Hom_{\mathbb{F}_{Q}}(E_{Q}, R^{\ast}).
    \label{eq:boundary-code}
  \end{equation}
  Its restriction rank and rank support are those of
  \Cref{subsec:operator-code-background}.
  Each codeword is an $\mathbb{F}_{Q}$-linear map
  $c \colon E_{Q} \to R^{\ast}$:
  for a linear functional $h \colon \Delta(E) \to \mathbb{F}_{Q}$,
  its image $c \coloneqq \bar{\partial}^{\ast}h$ is given by
  $c(x)(b) = h\bigl( \bar{\partial}(x\otimes b) \bigr)$
  for $x \in E_{Q}$ and $b \in R$.
\end{definition}

The name reflects the cohomological role of the dual boundary map.
Regard $\bar\partial$ as the boundary map of the two-term chain complex
with $E_{Q}\otimes R$ in degree $1$ and $\Delta(E)$ in degree $0$.
Under the tensor-dual identification,
$\mathcal{C}_{\partial}$ is precisely
its space of degree-one coboundaries.
This agrees with the terminology for simplicial complexes in
\cite[Sections~2.1 and~2.3]{McCulloughNewman2019};
here the code is equipped with the rank metric of \Cref{subsec:operator-code-background}.

\begin{proposition} \label{prop:boundary-rank-equality}
  For every $U \leq E$,
  \begin{equation}
    \rho_{\mathcal{C}_{\partial}}(U) = \rho_{H}(U).
    \label{eq:boundary-rank-equality}
  \end{equation}
  Consequently,
  $\mathcal{P}_{\mathcal{C}_{\partial}} = \mathcal{P}_{H}$,
  $\dim_{\mathbb{F}_{Q}}\mathcal{C}_{\partial} = \rho_{H}(E)$,
  and $P_{\mathcal{C}_{\partial}} = P_{H}$.
\end{proposition}

\begin{proof}
  Restricting $\bar{\partial}$ to $U_{Q} \otimes R$
  and taking its image as codomain gives a surjection
  $\bar{\partial}_{U}\colon U_{Q} \otimes R \to \Delta(U)$.
  Under the tensor-dual identification,
  its dual is an injection
  $\bar{\partial}_{U}^{\ast} \colon \Delta(U)^{\ast}
  \to \Hom_{\mathbb{F}_{Q}}(U_{Q}, R^{\ast})$.
  Corestrict $\bar{\partial}^{\ast}$ to the isomorphism
  $\bar{\partial}^{\ast} \colon \Delta(E)^{\ast} \to \mathcal{C}_{\partial}$.
  Together with the vertical restriction maps,
  these give the diagram
  \begin{equation*}
    \begin{tikzcd}[column sep=large, row sep=large]
      \Delta(E)^{\ast}
        \arrow[r, "{\bar{\partial}^{\ast}}", "\cong"']
        \arrow[d, two heads, "{h \mapsto \res{h}{\Delta(U)}}"']
      & \mathcal{C}_{\partial}
        \arrow[d, "{c \mapsto \res{c}{U_{Q}}}"] \\
      \Delta(U)^{\ast}
        \arrow[r, hook, "{\bar{\partial}_{U}^{\ast}}"']
      & \Hom_{\mathbb{F}_{Q}}(U_{Q}, R^{\ast}).
    \end{tikzcd}
  \end{equation*}
  Both routes send a linear functional $h \colon \Delta(E) \to \mathbb{F}_{Q}$
  to the map $U_{Q}\to R^{\ast}$ given by
  $x \mapsto \left(b \mapsto h \bigl( \bar{\partial}(x\otimes b) \bigr) \right)$,
  so the diagram commutes.
  Every linear functional on $\Delta(U)$ extends to $\Delta(E)$.
  The left-hand restriction map is therefore surjective,
  and the image of the right-hand restriction map
  is the image of $\bar\partial_{U}^{\ast}$.
  Since $\bar{\partial}_{U}^{\ast}$ is injective,
  $\rho_{\mathcal{C}_{\partial}}(U) = \dim_{\mathbb{F}_{Q}}\Delta(U) = \rho_{H}(U)$.
  Taking $U = E$ gives the dimension statement,
  and equality of the rank functions gives
  the remaining identities.
\end{proof}

For the boundary representation of \Cref{ex:partial-spread-hypergraph},
write $\Tr_{\mathbb{F}_{8}/\mathbb{F}_{2}} \colon \mathbb{F}_{8} \to \mathbb{F}_{2}$ for the field trace and
identify $\mathbb{F}_{8}$ with $R^{\ast}$ via the isomorphism
$\mathbb{F}_{8} \to R^{\ast}$, $a \mapsto \bigl( y \mapsto \Tr_{\mathbb{F}_{8}/\mathbb{F}_{2}}(ay) \bigr)$.
Since $J \colon \mathbb{F}_{8}^{2} \to Z$ is an isomorphism,
every $\mathbb{F}_{2}$-linear functional
$f \colon Z \to \mathbb{F}_{2}$ has a unique expression
$f\bigl( J(u, v) \bigr) = \Tr_{\mathbb{F}_{8}/\mathbb{F}_{2}}(au + bv)$
with $a, b \in \mathbb{F}_{8}$.
Hence
\begin{equation*}
  (\bar{\partial}^{\ast}f)(x)(y)
  = f\bigl( J(xy, x^{2}y) \bigr)
  = \Tr_{\mathbb{F}_{8}/\mathbb{F}_{2}}\bigl( y(ax + bx^{2}) \bigr).
\end{equation*}
For $a, b \in \mathbb{F}_{8}$,
define the map
$L_{a, b} \colon \mathbb{F}_{8} \to \mathbb{F}_{8}$
by $L_{a, b}(x) \coloneqq ax + bx^{2}$.
Thus $\mathcal{C}_{\partial} = \left\{ L_{a, b} \bigmid a, b \in \mathbb{F}_{8} \right\}$.
If exactly one of $a$, $b$ is nonzero, then $L_{a, b}$ has rank three.
If both are nonzero, then $\ker L_{a, b} = \mathbb{F}_{2}(a/b)$,
so its rank is two.
The rank distribution in ranks zero through three is $(1, 0, 49, 14)$,
and the restriction-rank function is \eqref{eq:partial-spread-rank}
by \Cref{prop:boundary-rank-equality}.

Choosing $\mathbb{F}_{2}$-bases gives a six-dimensional $3 \times 3$ matrix code
attaining the Singleton bound $6 = 3(3 - 2 + 1)$,
hence a maximum-rank-distance (MRD) code
\cite[Theorem~2.3 and Definition~2.4]{BNRS2019}.
The code is also two-dimensional over $\mathbb{F}_{8}$;
evaluation on an $\mathbb{F}_{2}$-basis of $\mathbb{F}_{8}$
identifies it with a $[3,2,2]_{8/2}$ Gabidulin code \cite{Gabidulin1985}.
Expanding these evaluations over $\mathbb{F}_{2}$
recovers the matrix code up to transposition.

\subsection{Colourings and full-support tuples}

To pass from vertex colourings to the coboundary code,
restrict their linear extensions to $\Delta(E)$.
This factors out the unconstrained directions,
including common translations, while preserving properness.

\begin{definition} \label{def:essential-colouring}
  An \emph{essential colouring of dimension $t$}
  is an $\mathbb{F}_{Q}$-linear map
  $f\colon\Delta(E)\to\mathbb{F}_{Q}^{t}$.
  It is \emph{proper} if
  $\Delta(p)\nleq\ker f$ for every $p\in\mathbb{P}(E)$.
\end{definition}

For a vertex colouring $\gamma \colon V \to \mathbb{F}_{Q}^{t}$,
let $\widetilde{\gamma} \colon \mathbb{F}_{Q}^{V} \to \mathbb{F}_{Q}^{t}$
be its linear extension.
The restriction map
$(\mathbb{F}_{Q}^{t})^{V} \to
\Hom_{\mathbb{F}_{Q}}(\Delta(E), \mathbb{F}_{Q}^{t})$,
$\gamma \mapsto \res{\widetilde{\gamma}}{\Delta(E)}$,
is surjective, with fibre size
\begin{equation}
  Q^{t(\card{V} - \rho_{H}(E))}.
  \label{eq:vertex-essential-fibre}
\end{equation}
Consequently, \eqref{eq:q-hypergraph-normalisation} implies that
the number of proper essential colourings of dimension $t$ is $P_{H}(Q^{t})$.

\Cref{thm:lattice-block-correspondence} with $J=\mathbb{P}(E)$ gives a block
code for every incidence map.  A boundary representation realises its
coordinates in $R^{\ast}$ by a single linear operator: for $0\neq x_{p}\in p$,
the surjection
$R\to\Delta(p)$, $b\mapsto\partial(x_{p}\otimes b)$, dualises to an
injection $\Delta(p)^{\ast}\to R^{\ast}$ sending
$\res{h}{\Delta(p)}$ to $(\bar\partial^{\ast}h)(x_{p})$ for every linear
functional $h\colon\Delta(E)\to\mathbb{F}_{Q}$.
For $Q=q$ and column-nondegenerate $\mathcal{C}_{\partial}$, this realisation
of the block code recovers, up to equivalence, the column-Hamming-metric
code of \cite[Definition~6.1]{AlfaranoBorelloNeri2026}.
When the matrix code is also row-nondegenerate, this block construction
gives the extended additive Hamming-metric code of
\cite[Definition~3.5]{AlfaranoDegen2026}, after transposing our coordinate
matrices to match their convention.

Rank support then recovers the associated flat.
Here $\Delta^{\mathrm{R}}\colon\mathcal{L}_{Q}(\Delta(E))\to\mathcal{L}_{q}(E)$
denotes the right adjoint of the corestriction of $\Delta$ to
$\mathcal{L}_{Q}(\Delta(E))$.

\begin{theorem} \label{thm:colouring-support-correspondence}
  For $t \geq 0$, write an essential colouring
  $f \colon \Delta(E) \to \mathbb{F}_{Q}^{t}$ as $f = (f_{1}, \dots, f_{t})$,
  with coordinate functionals $f_{i} \colon \Delta(E) \to \mathbb{F}_{Q}$.
  The dual boundary map gives a natural bijection
  between these colourings and ordered tuples of codewords:
  \begin{equation}
    \Hom_{\mathbb{F}_{Q}}(\Delta(E), \mathbb{F}_{Q}^{t}) \to \mathcal{C}_{\partial}^{t},
    \quad
    f \mapsto \left( \bar{\partial}^{\ast}f_{1}, \dots, \bar{\partial}^{\ast} f_{t} \right).
    \label{eq:colouring-support-bijection}
  \end{equation}
  The corresponding codewords
  $c_{i} \coloneqq \bar{\partial}^{\ast} f_{i} \colon E_{Q} \to R^{\ast}$
  have joint rank support
  \begin{equation} \label{eq:colouring-support-flat}
    \sum_{i=1}^{t} \rsupp_{q}(c_{i})
    = \bigl(\Delta^{\mathrm{R}}(\ker f)\bigr)^{\circ}.
  \end{equation}
  In particular, proper essential colourings correspond precisely
  to tuples whose joint rank support is $E^{\vee}$.
  For $t = 0$, the sum is zero.
\end{theorem}

\begin{proof}
  Since $\bar{\partial}^{\ast}$ identifies $\Delta(E)^{\ast}$
  with $\mathcal{C}_{\partial}$,
  \eqref{eq:colouring-support-bijection} is a bijection
  before properness is imposed.
  For $x \in E \setminus \{ 0 \}$ and $b \in R$,
  \begin{equation*}
    c_{i}(x)(b) = f_{i}\bigl( \bar{\partial}(x \otimes b) \bigr).
  \end{equation*}
  Since $\bar{\partial}(\mathbb{F}_{Q}x \otimes R) = \Delta(\langle x \rangle)$,
  the inclusion $\Delta(\langle x \rangle) \leq \ker f$
  is equivalent to $c_{i}(x) = 0$ for every $i$.
  Adjunction therefore gives
  \begin{equation*}
    \Delta^{\mathrm{R}}(\ker f)
    = \bigcap_{i = 1}^{t} \ker(\res{c_{i}}{E}).
  \end{equation*}
  Here $\res{c_{i}}{E} \colon E \to R^{\ast}$ is $\mathbb{F}_{q}$-linear.
  Taking annihilators proves \eqref{eq:colouring-support-flat}.
  Properness means that the associated flat is zero;
  when $t = 0$, the empty intersection is $E$.
\end{proof}

The correspondence also interprets the pairs counted in
\Cref{cor:coupled-pair-count}.
For integers $a, b \geq 0$,
let $f \colon \Delta(E) \to \mathbb{F}_{Q}^{a}$ and
$g \colon \Delta(E) \to \mathbb{F}_{Q}^{b}$ be essential colourings, and let
$S_{f}, S_{g} \leq E^{\vee}$ be the joint rank supports of
their corresponding codeword tuples.
Since annihilators reverse inclusion,
\begin{equation*}
  \Delta^{\mathrm{R}}(\ker f) \leq \Delta^{\mathrm{R}}(\ker g)
  \iff
  S_{g} \leq S_{f}.
\end{equation*}
Consequently, \eqref{eq:coupled-pair-count},
evaluated at the parameter pair $(Q^{a}, Q^{b})$,
with $d = \dim_{\mathbb{F}_{Q}} \Delta(E)$,
counts pairs of codeword tuples with this inclusion of joint rank supports.

For $Q = q$, if $\mathcal{C}_{\partial}$ is column-nondegenerate,
\eqref{eq:colouring-support-flat} corresponds to
the column-system identities for codewords and subcodes in
\cite[Lemmas~3.5 and~3.15]{AlfaranoBorelloNeri2026}.
Here the boundary representation identifies the annihilator of the joint
rank support with the flat of unsatisfied vertex constraints,
giving the equivalence between properness and full joint rank support.

Applying \eqref{eq:colouring-support-flat} to a basis of each subcode shows
that $A_{F,r}$ in \Cref{cor:flat-subcode-count} counts the $r$-dimensional
$\mathbb{F}_{Q}$-subcodes of $\mathcal{C}_{\partial}$ with joint rank support
$F^{\circ}$.  In particular, \eqref{eq:flat-subcode-expansion} expresses
$P_{H}(z)$ in terms of the full-support counts $A_{0,r}$.
For $Q=q$, the subcode counts $A_{F,r}$ also follow from
\cite[Theorem~6.5 and its third application]{AlfaranoByrne2026}.

We now compare the least target dimension with the critical exponent and
the rank-support covering dimension of \Cref{subsec:operator-code-background}.

\begin{definition} \label{def:linear-chromatic-dimension}
  The \emph{linear chromatic dimension} of $H$ over $\mathbb{F}_{Q}$ is
  \begin{equation*}
    \cdim_{Q}(H)
    \coloneqq
    \min \left\{ t \geq 0 \bigmid \chi_{H}(Q^{t}) > 0 \right\},
  \end{equation*}
  with value $\infty$ if no proper colouring exists.
\end{definition}

For boundary-representable $H$, \eqref{eq:critical-colouring-form},
\eqref{eq:span-joint-rank-support}, and
\Cref{thm:colouring-support-correspondence} give
\begin{equation}
  \cdim_{Q}(H)
  = c(\mathcal{P}_{H};Q)
  = \covdim_{q}(\mathcal{C}_{\partial}).
  \label{eq:colour-critical-covering}
\end{equation}
These quantities are finite precisely when $\Delta(p) \neq 0$
for every $p\in\mathbb{P}(E)$, equivalently when
$\rsupp_{q}(\mathcal{C}_{\partial}) = E^{\vee}$.
Indeed, a zero atomic incidence space precludes a proper colouring,
whereas otherwise any injective map
$\Delta(E)\to\mathbb{F}_{Q}^{\rho_{H}(E)}$ is proper.

For $H = G^{\mathrm{inc}}$, we obtain
$\cdim_{Q}(H)=\lceil\log_{Q}\chi(\Gamma_{G})\rceil$
from \Cref{prop:incidence-space-realisation,prop:mobius-counting},
with value $\infty$ when no proper colouring exists.
The ordinary chromatic number requires a specified partition model;
linear chromatic dimension is defined for every incidence-space $q$-hypergraph.

For $H_{\mathrm{ps}}$, the equality $\Delta(E)=Z$ identifies essential
colourings with vertex colourings modulo common translation.  The map
$\mathbb{F}_{2}^{V}/\langle\mathbf{1}_{V}\rangle\to\mathcal{C}_{\partial}$,
$[\gamma]\mapsto L_{a_{\gamma},b_{\gamma}}$, sends the fourteen proper binary
classes in \eqref{eq:partial-spread-proper-binary} to the rank-three
codewords, where $\mathbf{1}_{V}$ is the constant-one colouring.
Equation~\eqref{eq:partial-spread-evaluations} gives the full-support tuple counts.

Alfarano and Byrne's rank-metric Critical Theorem counts tuples with any
prescribed rank support \cite[Theorem~4.3]{AlfaranoByrne2026}.
To recover these counts in our normalisation, put
$n\coloneqq\dim_{\mathbb{F}_{q}}E$ and $r\coloneqq\dim_{\mathbb{F}_{Q}}R$.
Choose $\mathbb{F}_{q}$-bases of $E$ and of $R^{\ast}$ after restriction of
scalars.  For each codeword $c\colon E_{Q}\to R^{\ast}$ in
$\mathcal{C}_{\partial}$, let
$M_{c}\in\Mat_{sr\times n}(\mathbb{F}_{q})$ represent its
$\mathbb{F}_{q}$-linear restriction $\res{c}{E}\colon E\to R^{\ast}$.
Each $M_{c}^{\mathsf{T}}$ has column support
$\rsupp_{q}(c)$ under the dual-basis identification.  The code
$\mathcal{D}\coloneqq\left\{M_{c}^{\mathsf{T}}\bigmid
c\in\mathcal{C}_{\partial}\right\}$ has restriction rank $s\rho_{H}$, since
restriction of scalars multiplies the dimensions in
\Cref{prop:boundary-rank-equality} by $s$.
Its characteristic polynomial is therefore
$P_{\mathcal{D}}(z)=P_{H}(z^{s})$.
For $t\geq1$ and $n,sr\geq2$, the cited theorem gives the full-support count
$P_{H}((q^{t})^{s})=P_{H}(Q^{t})$; the remaining cases follow by
M\"obius inversion.  By \Cref{thm:colouring-support-correspondence}, if an
essential colouring for $\Delta$ has associated flat $F$, then its codeword
tuple has joint rank support $F^{\circ}$.

\subsection{Vertex realisation in a zero-sum space}

Identifying a rank-metric code's dual with a zero-sum space supplies a vertex
realisation and colourings modulo common translation.  This complements
the code--system correspondence of
\cite[Theorem~3.6]{AlfaranoBorelloNeri2026} and permits the partition
comparison of \Cref{prop:incidence-space-realisation}.

\begin{proposition} \label{prop:vertex-realisation-difference-space}
  Let $\mathcal{C}$ be an $\mathbb{F}_{Q}$-linear rank-metric code of dimension $k$,
  whose codewords are $\mathbb{F}_{Q}$-linear maps $c \colon E_{Q} \to R^{\ast}$,
  and let $V$ be a labelled set of size $k+1$.
  Choose an isomorphism $j \colon \mathcal{C}^{\ast} \to \ZeroSum{\mathbb{F}_{Q}}{V}$ and,
  under the canonical identification
  $\Hom_{\mathbb{F}_{Q}}(E_{Q}, R^{\ast}) \cong (E_{Q} \otimes R)^{\ast}$,
  let $i \colon \mathcal{C} \hookrightarrow (E_{Q} \otimes R)^{\ast}$ be the inclusion.
  Identify $E_{Q}\otimes R$ with its bidual,
  so that the dual of $i$ is
  $i^{\ast}\colon E_{Q}\otimes R\to\mathcal{C}^{\ast}$.
  Define $\partial_{\mathcal{C}} \coloneqq j \circ i^{\ast} \colon E_{Q} \otimes R \twoheadrightarrow \ZeroSum{\mathbb{F}_{Q}}{V}$
  and an incidence map
  \begin{equation}
    \Delta_{\mathcal{C}} \colon \mathcal{L}_{q}(E) \to \mathcal{L}_{Q}\bigl( \ZeroSum{\mathbb{F}_{Q}}{V} \bigr),
    \quad
    U \mapsto \partial_{\mathcal{C}}(U_{Q}\otimes R).
    \label{eq:code-boundary-map}
  \end{equation}
  Then $H_{\mathcal{C}}\coloneqq(V,E,\Delta_{\mathcal{C}})$
  is an incidence-space $q$-hypergraph
  with underlying polymatroid $\mathcal{P}_{\mathcal{C}}$.
  The pair $(R,\partial_{\mathcal{C}})$ is a boundary representation
  of $H_{\mathcal{C}}$ with coboundary code $\mathcal{C}$.
  If $R=\mathbb{F}_{Q}$, then $H_{\mathcal{C}}$ is an incidence-space $q$-graph.
  Moreover,
  \begin{equation}
    \chi_{H_{\mathcal{C}}}(z)=zP_{\mathcal{C}}(z).
    \label{eq:minimal-code-vertex-normalisation}
  \end{equation}
\end{proposition}

\begin{proof}
  The dual $i^{\ast} \colon E_{Q} \otimes R \twoheadrightarrow \mathcal{C}^{\ast}$
  is surjective, so $\partial_{\mathcal{C}}$ is surjective and
  $\Delta_{\mathcal{C}}(E)=\ZeroSum{\mathbb{F}_{Q}}{V}$.
  By construction, $\Delta_{\mathcal{C}}$ preserves joins and the minimum
  element, and $\partial_{\mathcal{C}}$ is a boundary representation.
  Under the canonical bidual identifications, the dual maps
  are $j^{\ast}\colon(\ZeroSum{\mathbb{F}_{Q}}{V})^{\ast}\to\mathcal{C}$ and
  $i^{\ast\ast}\colon\mathcal{C}\to(E_{Q}\otimes R)^{\ast}$.
  Thus
  $\partial_{\mathcal{C}}^{\ast}\colon
  \bigl( \ZeroSum{\mathbb{F}_{Q}}{V} \bigr)^{\ast} \to (E_{Q}\otimes R)^{\ast}$
  equals $i^{\ast\ast}\circ j^{\ast}$.
  Since $j^{\ast}$ is an isomorphism,
  the image of $\partial_{\mathcal{C}}^{\ast}$ is $i(\mathcal{C})$,
  identified with $\mathcal{C}$.
  The polymatroid identity follows from \Cref{prop:boundary-rank-equality}.
  If $\dim R=1$, each atomic image has dimension at most one.
  Finally, $\rho_{H_{\mathcal{C}}}(E)=k=\card{V}-1$,
  and \eqref{eq:minimal-code-vertex-normalisation}
  follows from \eqref{eq:q-hypergraph-normalisation}.
\end{proof}

\begin{remark}
  Since $\dim\ZeroSum{\mathbb{F}_{Q}}{V}=\card{V}-1$, the proposition uses
  the minimum possible number of vertices.  For $\card{V}\geq k+1$, an
  injection $j\colon\mathcal{C}^{\ast}\hookrightarrow\ZeroSum{\mathbb{F}_{Q}}{V}$
  gives the same construction with
  $\chi_{H_{\mathcal{C}}}(z)=z^{\card{V}-k}P_{\mathcal{C}}(z)$.
  The incidence map can depend on $j$.  For every choice of $j$, the
  coboundary code is $\mathcal{C}$ and the rank function is $\rho_{\mathcal{C}}$.

  When $R=\mathbb{F}_{Q}$, identify $E_{Q}\otimes R$ with $E_{Q}$ and choose
  an $\mathbb{F}_{q}$-basis of $E$.  The boundary map
  $\partial\colon E_{Q}\to\ZeroSum{\mathbb{F}_{Q}}{V}$ then has a matrix
  $G\in\mathbb{F}_{Q}^{V\times n}$ with
  $\boldsymbol{1}_{V}^{\mathsf{T}}G=0$, where $\boldsymbol{1}_{V}$ is the
  column vector of ones indexed by $V$ and $n\coloneqq\dim_{\mathbb{F}_{q}}E$.
  If the columns of $A_{U}$ form an $\mathbb{F}_{q}$-basis of $U$, then
  \begin{equation}
    \Delta(U)=\colspan_{\mathbb{F}_{Q}}(GA_{U})
    \quad\text{and}\quad
    \mathcal{C}_{\partial}=\rowspan_{\mathbb{F}_{Q}}(G).
    \label{eq:incidence-matrix-q-graph}
  \end{equation}
  Concretely, for a generator matrix
  $G_{0}\in\mathbb{F}_{Q}^{k\times n}$ of a $k$-dimensional code
  $\mathcal{C}\leq\mathbb{F}_{Q}^{n}$, set
  \begin{equation}
    G\coloneqq\begin{pmatrix}
        G_{0}\\
        -\boldsymbol{1}_{k}^{\mathsf{T}}G_{0}
      \end{pmatrix}
    \in\mathbb{F}_{Q}^{(k+1)\times n}.
    \label{eq:augmented-generator-matrix}
  \end{equation}
  Here $\boldsymbol{1}_{k}$ is the column vector of $k$ ones.
  For $k=0$, take $G_{0}$ to be the empty matrix and the sole row of $G$ to be
  zero.  Then $\boldsymbol{1}_{k+1}^{\mathsf{T}}G=0$ and
  $\rowspan_{\mathbb{F}_{Q}}(G)=\mathcal{C}$, so
  \eqref{eq:incidence-matrix-q-graph} gives the realisation in
  \Cref{prop:vertex-realisation-difference-space}.  A vertex colouring matrix
  $Y\in\mathbb{F}_{Q}^{t\times(k+1)}$ gives the tuple of codewords formed
  by the rows of $YG$; it is proper exactly when their joint
  $\mathbb{F}_{q}$-rank support equals $E^{\vee}$.
\end{remark}
 
\subsection*{Declaration of generative AI and AI-assisted technologies in the manuscript preparation process}

During the preparation of this work,
the author used ChatGPT and Codex (OpenAI)
in order to assist with manuscript review and revision.
After using these tools,
the author reviewed and edited the content as needed
and takes full responsibility for the content of the published article. 
\subsection*{Acknowledgements}

This work was supported by
the Japan Society for the Promotion of Science (JSPS) KAKENHI Grant Number JP25K17298. 
  \bibliography{references}
\bibliographystyle{amsalpha}
\end{document}